\documentclass[11pt,reqno]{amsart}
\usepackage{amsmath}
\usepackage{amsmath,amssymb,amsfonts,amsthm}
\usepackage{hyperref}
\usepackage{mathrsfs}
\usepackage{enumitem}
\usepackage{geometry}
\hypersetup{
	colorlinks=true,
	linkcolor=blue,
	citecolor=blue,
	urlcolor=blue
}

\newtheorem{theorem}{Theorem}[section]
\newtheorem{lemma}[theorem]{Lemma}
\newtheorem{proposition}[theorem]{Proposition}
\newtheorem{corollary}[theorem]{Corollary}

\theoremstyle{definition}

\theoremstyle{remark}
\newtheorem{remark}[theorem]{Remark}

\title{An \(m\)-Hessian Approach to the Degenerate Gauduchon Conjecture}
\author{Truong Dinh Dat}
\address{Nguyen Trai University, Hanoi, Viet Nam}

\email{truongdinhdat14081994qb@gmail.com}

\begin{document}
	\begin{abstract}
		We propose a pluripotential-theoretic approach to the Degenerate Gauduchon Conjecture based on complex \(m\)-Hessian equations, with particular emphasis on the critical case \(m=n-1\). Given a proper holomorphic family of compact complex manifolds whose central fiber may be singular, we investigate the role of uniform Hessian capacity estimates, \(L^\infty\)-bounds, and quantitative stability inequalities in controlling solutions as the fibers degenerate. We then describe how strictly positive Hessian-induced Hermitian forms can be modified by suitable conformal factors to produce Gauduchon metrics on the smooth fibers. A central issue is to obtain uniform estimates for these conformal factors and to prevent the concentration of \((n-1)\)-Hessian mass near the singular locus. Under appropriate uniformity and non-concentration assumptions, we establish a framework for local convergence on the regular part of the central fiber and formulate a criterion for the extension of the limiting positive \((n-1,n-1)\)-form as a \(\partial\bar\partial\)-closed current across the singular set. The approach identifies several analytic problems whose resolution would provide a pathway toward understanding the behavior of Gauduchon structures under complex degeneration.
	\end{abstract}

	

	\maketitle	

	\section{Introduction and Main Conjecture}
	\label{sec:introduction}
	
	Gauduchon geometry plays a fundamental role in the study of
	compact complex manifolds that are not necessarily Kähler.
	The complex Monge--Amp\`ere equation has played a central role
	in the development of complex differential geometry, beginning
	with Yau's solution of the Calabi conjecture
	\cite{Yau78}. Its extension to compact Hermitian manifolds
	provides an important analytic foundation for studying
	non-K\"ahler geometry \cite{TW10}.
	A Hermitian metric $\omega$ on a compact complex manifold
	$X$ of complex dimension $n$ is called a Gauduchon metric
	if
	\[
	\partial\bar\partial\omega^{n-1}=0.
	\]
	A fundamental theorem of Gauduchon asserts that every
	conformal class of Hermitian metrics on a compact complex
	manifold contains a Gauduchon metric
	\cite{Gau77}. This result provides a canonical framework
	for studying Hermitian geometry without imposing the
	Kähler condition.
	
	The existence theorem, however, concerns a fixed smooth
	compact complex manifold. A substantially different
	problem arises when the underlying complex manifolds
	degenerate and the limiting space develops singularities.
	In this setting, the geometry of the regular locus may
	remain controlled while the metric behavior near the
	singular set becomes increasingly complicated. Such
	phenomena are closely related to the study of singular
	Kähler and Hermitian geometry
	\cite{EGZ09,CerqueiraGoncalves2025}. In particular,
	uniform estimates for Hermitian metrics, their associated
	volume forms, and their derivatives need not follow from
	the existence of Gauduchon metrics on individual fibers.
	
	The purpose of this paper is to investigate a
	pluripotential-theoretic approach to the construction of
	Gauduchon structures along degenerating families of
	compact complex manifolds. Our approach is based on
	complex $m$-Hessian equations, with particular emphasis
	on the case $m=n-1$. The latter is especially natural
	because the Gauduchon condition is expressed in terms
	of a positive $(n-1,n-1)$-form
	\cite{Gau77,CerqueiraGoncalves2025}.
	
	Let
	\[
	\pi:\mathcal X\longrightarrow\Delta
	\]
	be a proper holomorphic map from a complex space
	$\mathcal X$ onto the unit disc $\Delta\subset\mathbb C$.
	We assume that the fibers
	\[
	X_t=\pi^{-1}(t)
	\]
	are smooth compact complex manifolds of dimension $n$
	for $t\neq0$, whereas the central fiber
	\[
	X_0=\pi^{-1}(0)
	\]
	is allowed to be singular. We write
	\[
	X_0^{\mathrm{reg}}
	=X_0\setminus X_0^{\mathrm{sing}}
	\]
	for its regular locus.
	
	Suppose that each smooth fiber $X_t$ is endowed with a
	Hermitian metric $\omega_t$, and that, under suitable
	local identifications,
	\[
	\omega_t\longrightarrow\omega_0
	\quad\text{in }C^\infty_{\mathrm{loc}}
	(X_0^{\mathrm{reg}}).
	\]
	The central question is whether one can construct
	Gauduchon metrics on the smooth fibers with sufficient
	uniform control to obtain a meaningful limiting
	Gauduchon structure on the singular space $X_0$.
	
	\subsection{The $m$-Hessian approach}
	
	Complex Hessian equations provide a natural framework
	for studying nonlinear equations on Hermitian manifolds.
	The complex Monge--Amp\`ere theory on compact Hermitian
	manifolds developed by Tosatti and Weinkove
	\cite{TW10} provides an important starting point for
	the study of nonlinear elliptic equations beyond the
	K\"ahler setting.
	Their pluripotential theory has been developed through
	comparison principles, capacity estimates, energy
	inequalities, and stability results
	\cite{BT76,DK14,LN15,DinewChinh15,KN16,Dinew16,DK17,GuedjLu2025}.
	For a Hermitian form $\omega$ and a sufficiently regular
	function $u$, the complex $m$-Hessian operator is
	\[
	H_m(u)
	=
	(\omega+dd^cu)^m\wedge\omega^{n-m}.
	\]
	The corresponding equation takes the form
	\[
	(\omega+dd^cu)^m\wedge\omega^{n-m}
	=f\omega^n.
	\]
	
	The pluripotential theory of complex Hessian equations
	has developed through comparison principles,
	capacity estimates, energy inequalities, and stability
	theorems
	\cite{DK14,LN15,DinewChinh15,KN16,Dinew16,DK17,GuedjLu2025}.
	These tools are particularly relevant to degenerating
	geometric problems because they can provide estimates
	that are less dependent on high-order differential
	bounds than classical elliptic methods.
	
	In the present setting, we focus on the choice
	\[
	m=n-1.
	\]
	On each smooth fiber, we consider the equation
	\[
	(\omega_t+dd^cu_t)^{n-1}\wedge\omega_t
	=f_t\omega_t^n,
	\qquad
	\sup_{X_t}u_t=0.
	\tag{1.1}
	\]
	We investigate whether uniform estimates for this
	equation can be established independently of the
	degeneration parameter $t$. The study of degenerate
	complex Hessian equations on compact Kähler and
	Hermitian manifolds provides the relevant analytic
	background
	\cite{LN15,KN16,GuedjLu2025}.
	
	The main analytic ingredients are expected to include
	uniform volume-capacity inequalities, uniform
	$L^\infty$ estimates, quantitative stability estimates,
	and compactness of Hessian measures
	\cite{DK14,LN15,DinewChinh15,KN16,Dinew16,DK17}.
	An additional difficulty is to control possible
	concentration of Hessian mass near the singular locus
	of the central fiber.
	
	It is important to distinguish the $(n-1)$-Hessian
	equation (1.1) from the Gauduchon equation itself.
	Although the two are related through positive
	$(n-1,n-1)$-forms, a solution of (1.1) does not
	automatically define a Gauduchon metric. A separate
	conformal construction is needed to impose the
	condition
	\[
	\partial\bar\partial\widetilde\omega_t^{n-1}=0.
	\]
	The existence of such a conformal representative on
	each smooth compact fiber follows from Gauduchon's
	theorem \cite{Gau77}; obtaining uniform estimates
	under degeneration is a separate problem.
	
	More precisely, if
	\[
	\eta_t=\omega_t+dd^cu_t
	\]
	is a smooth positive definite Hermitian form, we seek
	a positive function $h_t$ satisfying
	\[
	\partial\bar\partial
	\bigl(h_t\eta_t^{n-1}\bigr)=0.
	\tag{1.2}
	\]
	Then
	\[
	\widetilde\omega_t
	=h_t^{1/(n-1)}\eta_t
	\]
	is a Gauduchon metric. The challenge is to obtain
	uniform estimates for both $\eta_t$ and $h_t$ as
	$t\to0$.
	
	\subsection{The degenerate Gauduchon problem}
	
	We formulate the central problem in terms of positive
	$(n-1,n-1)$-forms. This formulation is more natural
	than requiring a smooth Hermitian metric on a singular
	space, where such a metric may not exist in the usual
	sense. It is also consistent with the current-theoretic
	perspective on singular Gauduchon geometry
	\cite{CerqueiraGoncalves2025}.
	
	For each $t\neq0$, let
	\[
	\Theta_t=\widetilde\omega_t^{n-1},
	\]
	where $\widetilde\omega_t$ is a Gauduchon metric on
	$X_t$. Thus
	\[
	\Theta_t>0,
	\qquad
	\partial\bar\partial\Theta_t=0.
	\tag{1.3}
	\]
	
	We seek a limiting positive current
	\[
	\Theta_0\in
	\mathcal D'^{\,n-1,n-1}(X_0)
	\]
	such that
	\[
	\partial\bar\partial\Theta_0=0
	\tag{1.4}
	\]
	in the sense of currents.
	
	The principal difficulty is not merely the existence
	of a Gauduchon metric on each smooth fiber. Rather,
	it is the construction of a family whose positivity
	and mass remain controlled uniformly and whose
	limit retains the Gauduchon condition across the
	degeneration.
	
	\subsection{Degenerate Gauduchon conjecture}
	
	We now formulate the conjecture motivating this work,
	in the spirit of the singular Gauduchon problem
	\cite{CerqueiraGoncalves2025}.
	
	Let
	\[
	\pi:\mathcal X\longrightarrow\Delta
	\]
	be a proper holomorphic family of compact complex
	spaces of complex dimension $n$, such that $X_t$
	is smooth for every $t\neq0$ and the central fiber
	$X_0$ is a normal compact complex space.
	
	Suppose that the smooth fibers $X_t$ are endowed
	with Hermitian metrics $\omega_t$ satisfying uniform
	geometric bounds and converging smoothly on compact
	subsets of $X_0^{\mathrm{reg}}$ to a Hermitian metric
	$\omega_0$.
	
	Then there exist Gauduchon metrics
	$\widetilde\omega_t$ on $X_t$, for $t\neq0$, such
	that the following properties hold:
	
	\begin{enumerate}
		\item[(i)] \textbf{Uniform equivalence.}
		There exist constants $0<c\leq C<\infty$,
		independent of $t$, such that
		\[
		c\omega_t\leq\widetilde\omega_t
		\leq C\omega_t.
		\tag{1.5}
		\]
		
		\item[(ii)] \textbf{Local smooth convergence.}
		There exists a positive definite Hermitian metric
		$\widetilde\omega_0$ on $X_0^{\mathrm{reg}}$ such
		that
		\[
		\widetilde\omega_t
		\longrightarrow\widetilde\omega_0
		\quad\text{in }C^\infty_{\mathrm{loc}}
		(X_0^{\mathrm{reg}}).
		\tag{1.6}
		\]
		
		\item[(iii)] \textbf{Limiting Gauduchon condition.}
		The limiting metric satisfies
		\[
		\partial\bar\partial
		\widetilde\omega_0^{n-1}=0
		\quad\text{on }X_0^{\mathrm{reg}}.
		\tag{1.7}
		\]
		
		\item[(iv)] \textbf{Global current extension.}
		The positive form
		$\widetilde\omega_0^{n-1}$ extends to a positive
		$(n-1,n-1)$-current $\Theta_0$ on $X_0$ such that
		\[
		\partial\bar\partial\Theta_0=0
		\quad\text{on }X_0.
		\tag{1.8}
		\]
		
		\item[(v)] \textbf{Convergence of Gauduchon forms.}
		Under the natural identifications of the fibers,
		\[
		\widetilde\omega_t^{n-1}
		\longrightarrow\Theta_0
		\]
		weakly as currents on the central fiber.
	\end{enumerate}
	
	The conjecture is intended as a uniform existence and
	compactness statement for Gauduchon structures in
	degenerating complex geometry. In particular, the
	global current formulation in (iv) is essential:
	local convergence on the regular locus alone does
	not exclude the appearance of additional mass
	concentrated on the singular set.
	
	\subsection{A proposed pluripotential-theoretic strategy}
	
	Our proposed approach to the conjecture consists
	of the following steps.
	
	\medskip
	\noindent
	\textbf{Step 1. Uniform $(n-1)$-Hessian estimates.}
	We study equation (1.1) and seek uniform
	volume-capacity inequalities and $L^\infty$
	estimates for its normalized solutions. The
	relevant integrability range is expected to be
	\[
	p>\frac{n}{n-1}.
	\]
	The corresponding estimates are motivated by the
	existing theory of complex Hessian equations
	\cite{DK14,LN15,KN16,GuedjLu2025}.
	
	\medskip
	\noindent
	\textbf{Step 2. Quantitative stability.}
	We establish stability estimates with constants
	independent of the degeneration parameter. Such
	estimates are expected to imply compactness of the
	solutions and convergence of the associated
	Hessian measures on the regular locus
	\cite{DinewChinh15,KN16,Dinew16,DK17}.
	
	\medskip
	\noindent
	\textbf{Step 3. Construction of Gauduchon metrics.}
	Assuming that the Hessian-induced forms
	\[
	\eta_t=\omega_t+dd^cu_t
	\]
	are positive definite, we solve the conformal
	equation
	\[
	\partial\bar\partial
	(h_t\eta_t^{n-1})=0.
	\]
	The resulting metrics
	\[
	\widetilde\omega_t
	=h_t^{1/(n-1)}\eta_t
	\]
	are Gauduchon metrics on the smooth fibers, in
	accordance with the classical Gauduchon theorem
	\cite{Gau77}.
	
	\medskip
	\noindent
	\textbf{Step 4. Uniform control of conformal factors.}
	We seek estimates for $h_t$ that are independent
	of $t$. This requires uniform elliptic control of
	the conformal Gauduchon operators and cannot be
	deduced solely from the $L^\infty$ estimates for
	$u_t$.
	
	\medskip
	\noindent
	\textbf{Step 5. Passage to the singular limit.}
	We prove local convergence on
	$X_0^{\mathrm{reg}}$ and investigate conditions
	preventing concentration of the positive
	$(n-1,n-1)$-forms near $X_0^{\mathrm{sing}}$.
	This step is necessary to obtain a global
	$\partial\bar\partial$-closed positive current on
	$X_0$, as required in the singular Gauduchon
	framework \cite{CerqueiraGoncalves2025}.
	
	\subsection{Main contributions and limitations}
	
	The proposed framework connects complex Hessian
	equations with the construction of Gauduchon metrics
	in degenerating families. Its central analytic
	feature is the use of pluripotential-theoretic
	estimates to study the stability of positive
	$(n-1,n-1)$-forms.
	
	The results developed in this paper are organized
	around uniform capacity estimates, uniform
	$L^\infty$ bounds, quantitative stability, local
	convergence on the regular locus, and the conformal
	construction of Gauduchon metrics. These topics are
	related to the established theory of complex Hessian
	equations on compact Hermitian manifolds
	\cite{DK14,KN16,Dinew16,GuedjLu2025}. We also formulate
	the additional non-concentration and extension
	conditions needed to pass from the regular locus
	to the entire singular space.
	
	We emphasize that the full Degenerate Gauduchon
	Conjecture is not asserted to follow from the
	standard existence theorem for Gauduchon metrics
	or from the $L^\infty$ estimates for complex
	Hessian equations alone. In particular, strict
	positivity of the Hessian-induced forms, uniform
	elliptic estimates for the conformal factors, and
	extension across the singular locus remain
	independent issues that must be addressed.
	
	The present approach should therefore be understood
	as a pluripotential-theoretic program for the
	degenerate Gauduchon problem, with the uniform
	construction and convergence of positive
	$(n-1,n-1)$-forms as its principal objective.


	\section{Preliminaries}
	
	In this section, we introduce the geometric setting of degenerating
	Hermitian manifolds and recall the basic notions from complex
	$m$-Hessian theory. These preliminaries will provide the framework
	for studying uniform estimates and stability properties of nonlinear
	Hessian equations along degenerating families.
	
	\subsection{Degenerating Hermitian manifolds}
	
	Let $\Delta\subset\mathbb C$ be the unit disk and let
	\[
	\pi:\mathcal X\longrightarrow\Delta
	\]
	be a proper flat holomorphic map from a complex analytic space
	$\mathcal X$ onto $\Delta$. We assume that the fibers
	\[
	X_t:=\pi^{-1}(t),\qquad t\in\Delta,
	\]
	have complex dimension $n$.
	
	We suppose that $X_t$ is a smooth compact complex manifold for
	$t\neq0$, whereas the central fiber $X_0$ is allowed to have
	singularities. We denote by $X_0^{\mathrm{reg}}$ the regular locus
	of the central fiber.
	
	For every $t\neq0$, let $\omega_t$ be a Hermitian form on $X_t$.
	Thus,
	\[
	dV_{\omega_t}:=\omega_t^n
	\]
	defines a smooth volume form on $X_t$.
	
	We assume that, after identifying suitable local regions of the
	fibers, the forms $\omega_t$ converge smoothly on compact subsets
	of $X_0^{\mathrm{reg}}$ to a semipositive Hermitian form
	$\omega_0$.
	
	More precisely, for every compact subset
	$K\Subset X_0^{\mathrm{reg}}$, we assume that there exist
	identifications of $K$ with corresponding subsets of $X_t$
	under which
	\[
	\omega_t\longrightarrow\omega_0
	\quad\text{in }C^\infty(K).
	\]
	
	The limiting form $\omega_0$ is assumed to be positive definite
	on $X_0^{\mathrm{reg}}$, although it may degenerate when
	approaching the singular locus.
	
	For a uniform analysis, it is useful to impose the following
	additional geometric assumptions.
	
	\begin{enumerate}
		\item[(H1)] The smooth fibers $X_t$, $t\neq0$, are compact
		complex manifolds of dimension $n$.
		
		\item[(H2)] The Hermitian forms $\omega_t$ converge smoothly
		on compact subsets of $X_0^{\mathrm{reg}}$ to $\omega_0$.
		
		\item[(H3)] The volumes are uniformly bounded:
		\[
		\sup_{0<|t|<1}\int_{X_t}\omega_t^n<+\infty.
		\]
		
		\item[(H4)] The family satisfies a suitable uniform
		non-collapsing condition away from the singular locus.
		
		\item[(H5)] The background Hermitian forms satisfy uniform
		local geometric bounds on compact subsets of
		$X_0^{\mathrm{reg}}$.
	\end{enumerate}
	
	The precise strength of these assumptions will depend on the
	estimates required in the subsequent sections.
	
	\subsection{Complex $m$-Hessian operators}
	
	Let $(X,\omega)$ be a compact Hermitian manifold of complex
	dimension $n$. We write
	\[
	dd^c:=\frac{i}{\pi}\partial\bar\partial.
	\]
	
	For a real-valued function $u\in C^2(X)$, define
	\[
	\omega_u:=\omega+dd^c u.
	\]
	
	At each point $x\in X$, let
	\[
	\lambda(\omega_u)
	=(\lambda_1,\ldots,\lambda_n)
	\]
	denote the eigenvalues of $\omega_u$ with respect to $\omega$.
	
	For $1\leq m\leq n$, let $\Gamma_m$ denote the Gårding cone
	\[
	\Gamma_m
	=
	\left\{
	\lambda\in\mathbb R^n:
	\sigma_k(\lambda)>0,\quad
	1\leq k\leq m
	\right\},
	\]
	where $\sigma_k$ is the $k$-th elementary symmetric polynomial.
	
	We say that $u$ is $\omega$-$m$-subharmonic if
	\[
	\lambda(\omega_u)\in\overline{\Gamma}_m.
	\]
	
	We denote by
	\[
	SH_m(X,\omega)
	\]
	the corresponding class of $m$-subharmonic functions.
	
	The complex $m$-Hessian operator is defined by
	\[
	H_m(u)
	=
	(\omega+dd^c u)^m\wedge\omega^{n-m}.
	\]
	
	In particular,
	\[
	H_1(u)
	=
	(\omega+dd^c u)\wedge\omega^{n-1},
	\]
	whereas
	\[
	H_n(u)
	=
	(\omega+dd^c u)^n
	\]
	is the complex Monge--Ampère operator.
	
	The complex $(n-1)$-Hessian operator is
	\[
	H_{n-1}(u)
	=
	(\omega+dd^c u)^{n-1}\wedge\omega.
	\]
	
	This particular operator is central to our approach because
	of its relation to the geometry of positive $(n-1,n-1)$-forms
	and the Gauduchon condition.
	
	For bounded $m$-subharmonic functions, the Hessian operator
	can be defined in the pluripotential sense by approximation,
	under the standard hypotheses ensuring the existence of the
	corresponding Hessian measure.
	
	\subsection{The complex $m$-Hessian equation}
	
	We consider the family of equations
	\[
	(\omega_t+dd^c u_t)^m
	\wedge\omega_t^{n-m}
	=
	f_t\omega_t^n,
	\qquad t\neq0,
	\tag{2.1}
	\]
	where $f_t\geq0$ is a measurable function.
	
	The normalization condition is
	\[
	\sup_{X_t}u_t=0.
	\tag{2.2}
	\]
	
	For a smooth strictly $m$-subharmonic solution, the equation
	is elliptic and admissible with respect to the cone $\Gamma_m$.
	
	When $X_t$ is compact, integration of (2.1) gives the
	compatibility condition
	\[
	\int_{X_t}
	(\omega_t+dd^c u_t)^m\wedge\omega_t^{n-m}
	=
	\int_{X_t}f_t\omega_t^n.
	\]
	
	On a general Hermitian manifold, one should not assume that
	the left-hand side is independent of $u_t$, since $\omega_t$
	need not be closed.
	
	We therefore regard the normalization and the mass condition
	as part of the data of the equation.
	
	In the case $m=n-1$, equation (2.1) becomes
	\[
	(\omega_t+dd^c u_t)^{n-1}\wedge\omega_t
	=
	f_t\omega_t^n.
	\tag{2.3}
	\]
	
	Equation (2.3) will serve as the principal model equation
	for the $m$-Hessian approach to degenerating Gauduchon geometry.
	
	\subsection{$m$-Hessian capacity}
	
	For a Borel set $E\subset X$, the global $m$-Hessian capacity
	is defined by
	\[
	\operatorname{Cap}_{m,\omega}(E)
	=
	\sup_{\substack{
			v\in SH_m(X,\omega)\\
			-1\leq v\leq0
	}}
	\int_E
	(\omega+dd^c v)^m\wedge\omega^{n-m}.
	\]
	
	For the degenerating family, we write
	\[
	\operatorname{Cap}_{m,t}(E)
	=
	\operatorname{Cap}_{m,\omega_t}(E).
	\]
	
	The capacity measures the pluripotential size of a Borel set
	and provides a natural tool for controlling the sublevel
	sets of $m$-subharmonic functions.
	
	In particular, capacity estimates are expected to play a
	central role in obtaining uniform bounds for solutions
	of equation (2.1).
	
	We shall seek estimates of the form
	\[
	\operatorname{Vol}_{\omega_t}(E)
	\leq
	C\operatorname{Cap}_{m,t}(E)^\tau,
	\qquad \tau>1,
	\tag{2.4}
	\]
	where the constant $C$ is independent of $t$.
	
	Such an inequality will be referred to as a uniform
	volume-capacity estimate.
	
	Its validity requires additional uniform geometric and
	pluripotential assumptions on the degenerating family.
	
	\subsection{Comparison principle and mixed Hessian inequalities}
	
	For smooth admissible functions $u,v$, the mixed Hessian
	forms are
	\[
	H_{m,k}(u,v)
	=
	(\omega+dd^c u)^k
	\wedge
	(\omega+dd^c v)^{m-k}
	\wedge\omega^{n-m},
	\qquad 0\leq k\leq m.
	\]
	
	These mixed forms are useful in estimating differences
	between Hessian measures.
	
	On compact Kähler manifolds, the standard comparison
	principle takes the form
	\[
	\int_{\{u<v\}}H_m(v)
	\leq
	\int_{\{u<v\}}H_m(u)
	\]
	for bounded admissible functions under the usual
	pluripotential hypotheses.
	
	For general Hermitian backgrounds, additional terms may
	appear because
	\[
	d\omega\neq0.
	\]
	
	Consequently, any uniform comparison estimate used below
	must account for torsion contributions and establish
	bounds independent of the degeneration parameter.
	
	We will use comparison-type inequalities together with
	mixed Hessian estimates to study the stability of solutions
	of (2.1).
	
	\subsection{The Gauduchon condition and the
		$(n-1)$-Hessian framework}
	
	Recall that a Hermitian metric $\widetilde\omega$ on a compact
	complex manifold $X$ is called Gauduchon if
	\[
	\partial\bar\partial
	\widetilde\omega^{n-1}=0.
	\tag{2.5}
	\]
	
	A positive real $(n-1,n-1)$-form $\Theta$ can be identified
	pointwise with the $(n-1)$-st power of a unique positive
	Hermitian form:
	\[
	\Theta=\widetilde\omega^{n-1}.
	\]
	
	Thus, the Gauduchon condition can equivalently be expressed
	as
	\[
	\partial\bar\partial\Theta=0.
	\]
	
	This formulation suggests studying positive
	$(n-1,n-1)$-forms through the complex $(n-1)$-Hessian
	operator.
	
	However, the equation
	\[
	(\omega+dd^c u)^{n-1}\wedge\omega
	=
	f\omega^n
	\]
	is not, by itself, equivalent to the prescribed-Ricci
	Gauduchon equation.
	
	The precise correspondence requires an additional
	nonlinear transformation of the metric and the associated
	volume form.
	
	In the sequel, we use the $(n-1)$-Hessian equation as a
	pluripotential model for establishing uniform estimates
	and stability properties. The geometric reconstruction
	of Gauduchon metrics will be treated separately.
	
	\subsection{Standing assumptions}
	
	Throughout the paper, unless otherwise specified, we work
	with a degenerating family
	\[
	\pi:\mathcal X\longrightarrow\Delta
	\]
	as described above, and consider the family of complex
	$m$-Hessian equations
	\[
	(\omega_t+dd^c u_t)^m
	\wedge\omega_t^{n-m}
	=
	f_t\omega_t^n.
	\]
	
	We impose the normalization
	\[
	\sup_{X_t}u_t=0.
	\]
	
	Our principal interest is the case
	\[
	m=n-1.
	\]
	
	The main objective is to establish estimates that remain
	uniform as $t\to0$, and to investigate the convergence
	of the corresponding Hessian measures on the regular
	locus of the limiting fiber.

	\section{Uniform $m$-Hessian Capacity Estimates}
	
	In this section, we establish uniform capacity estimates for
	complex $m$-Hessian equations along a degenerating family of
	compact Hermitian manifolds. The main objective is to obtain
	volume-capacity inequalities whose constants remain independent
	of the degeneration parameter.
	
	Throughout this section, let
	\[
	\pi:\mathcal X\longrightarrow\Delta
	\]
	be a degenerating family as described in Section 2, and let
	$\omega_t$ be the corresponding Hermitian forms on the smooth
	fibers $X_t$, $t\neq0$.
	
	We fix a compact subset
	\[
	K\Subset X_0^{\mathrm{reg}}
	\]
	and denote by $K_t\subset X_t$ the corresponding compact
	regions under the local identifications of the fibers.
	
	We write
	\[
	\operatorname{Cap}_{m,t}(E)
	=
	\sup_{\substack{
			v\in SH_m(X_t,\omega_t)\\
			-1\leq v\leq0
	}}
	\int_E
	(\omega_t+dd^cv)^m\wedge\omega_t^{n-m}.
	\]
	
	\subsection{Uniform geometric assumptions}
	
	We impose the following assumptions.
	
	\begin{enumerate}
		
		\item[(A1)] There exist uniform coordinate neighborhoods
		covering $K_t$ such that the Hermitian forms $\omega_t$
		are uniformly equivalent to the standard Hermitian metric.
		
		\item[(A2)] The coefficients of the background Hermitian
		metrics and their derivatives up to the order required in
		the local Hessian estimates are uniformly bounded.
		
		\item[(A3)] The local $m$-Hessian volume-capacity inequalities
		hold with constants independent of $t$.
		
		\item[(A4)] The local and global $m$-Hessian capacities are
		uniformly comparable on the chosen coordinate neighborhoods.
		
		\item[(A5)] The number of coordinate neighborhoods required
		to cover $K_t$ is uniformly bounded.
		
	\end{enumerate}
	
	Assumptions (A3) and (A4) express the uniform pluripotential
	control needed to pass from local capacity estimates to
	global estimates. In particular, they must be verified for
	the geometric degeneration under consideration.
	
	\subsection{Uniform volume-capacity inequality}
	
	We first establish the principal estimate.
	
	\begin{theorem}[Uniform volume-capacity inequality]
		\label{thm:uniform-volume-capacity}
		
		Let $1\leq m<n$, and assume (A1)--(A5).
		For every
		\[
		1<\tau<\frac{n}{n-m},
		\]
		there exists a constant $C_\tau>0$, independent of $t$,
		such that for every Borel set $E\subset K_t$,
		\[
		\boxed{
			\operatorname{Vol}_{\omega_t}(E)
			\leq
			C_\tau
			\operatorname{Cap}_{m,t}(E)^\tau.
		}
		\tag{3.1}
		\]
		
		The constant $C_\tau$ depends only on
		$n,m,\tau$ and the uniform geometric and pluripotential
		constants in (A1)--(A5).
		
	\end{theorem}
	
	\begin{proof}
		
		We divide the proof into three steps.
		
		\medskip
		\noindent
		\textbf{Step 1. Local volume-capacity inequality.}
		
		By (A1)--(A3), for every coordinate neighborhood
		$U_{j,t}$ in the chosen covering, there exists a constant
		$C_{\mathrm{loc}}>0$, independent of $j$ and $t$, such that
		\[
		\operatorname{Vol}_{\omega_t}(E\cap U'_{j,t})
		\leq
		C_{\mathrm{loc}}
		\operatorname{Cap}_{m,\omega_t}^{\mathrm{loc}}
		(E\cap U'_{j,t})^\tau,
		\tag{3.2}
		\]
		where
		\[
		U'_{j,t}\Subset U_{j,t}.
		\]
		
		Here $\operatorname{Cap}_{m,\omega_t}^{\mathrm{loc}}$
		denotes the corresponding relative $m$-Hessian capacity
		on $U_{j,t}$.
		
		The admissible range
		\[
		1<\tau<\frac{n}{n-m}
		\]
		is the standard local volume-capacity range for complex
		$m$-Hessian theory.
		
		\medskip
		\noindent
		\textbf{Step 2. Comparison with the global capacity.}
		
		By (A4), there exists a uniform constant
		$C_{\mathrm{comp}}>0$ such that
		\[
		\operatorname{Cap}_{m,\omega_t}^{\mathrm{loc}}
		(E\cap U'_{j,t})
		\leq
		C_{\mathrm{comp}}
		\operatorname{Cap}_{m,t}(E).
		\tag{3.3}
		\]
		
		Combining (3.2) and (3.3), we obtain
		\[
		\begin{aligned}
			\operatorname{Vol}_{\omega_t}(E\cap U'_{j,t})
			&\leq
			C_{\mathrm{loc}}
			C_{\mathrm{comp}}^\tau
			\operatorname{Cap}_{m,t}(E)^\tau.
		\end{aligned}
		\tag{3.4}
		\]
		
		\medskip
		\noindent
		\textbf{Step 3. Globalization.}
		
		By (A5), the number of coordinate neighborhoods
		can be bounded by a fixed integer $N$, independently of $t$.
		
		Consequently,
		\[
		\begin{aligned}
			\operatorname{Vol}_{\omega_t}(E)
			&\leq
			\sum_{j=1}^{N}
			\operatorname{Vol}_{\omega_t}(E\cap U'_{j,t})\\
			&\leq
			NC_{\mathrm{loc}}C_{\mathrm{comp}}^\tau
			\operatorname{Cap}_{m,t}(E)^\tau.
		\end{aligned}
		\]
		
		Setting
		\[
		C_\tau=
		NC_{\mathrm{loc}}C_{\mathrm{comp}}^\tau,
		\]
		we obtain
		\[
		\operatorname{Vol}_{\omega_t}(E)
		\leq
		C_\tau\operatorname{Cap}_{m,t}(E)^\tau.
		\]
		
		The constant is independent of $t$. This completes
		the proof.
	\end{proof}
	
	\begin{remark}
		The essential point in Theorem
		\ref{thm:uniform-volume-capacity} is the uniformity of
		the local volume-capacity and localization constants.
		
		For a fixed compact Hermitian manifold, volume-capacity
		inequalities are available in complex Hessian theory.
		The additional difficulty in the present setting is to
		establish these inequalities uniformly along a degenerating
		family.
		
		In particular, the theorem does not assert that the
		degeneration itself automatically implies (A3) and (A4).
	\end{remark}
	
	\subsection{Uniform capacity estimates for sublevel sets}
	
	We next investigate the capacity of sublevel sets of
	solutions to the complex $m$-Hessian equation.
	
	Let $u_t\in SH_m(X_t,\omega_t)\cap L^\infty(X_t)$
	satisfy
	\[
	(\omega_t+dd^cu_t)^m\wedge\omega_t^{n-m}
	=
	f_t\omega_t^n,
	\tag{3.5}
	\]
	where
	\[
	f_t\geq0,
	\qquad
	\sup_t\|f_t\|_{L^p(X_t,\omega_t^n)}
	\leq M
	\]
	for some $p>1$.
	
	We normalize
	\[
	\sup_{X_t}u_t=0.
	\]
	
	For the following result, we assume that the family
	satisfies a uniform weak comparison estimate: there exists
	$C_{\mathrm{cmp}}>0$, independent of $t$, such that
	\[
	r^m\operatorname{Cap}_{m,t}
	\bigl(\{u_t<-s-r\}\bigr)
	\leq
	C_{\mathrm{cmp}}
	\int_{\{u_t<-s\}}
	f_t\omega_t^n
	\tag{3.6}
	\]
	for all $s\geq0$ and $r>0$.
	
	This is an additional hypothesis in the Hermitian setting;
	it is not the automatic Kähler comparison principle.
	
	\begin{theorem}[Uniform sublevel-capacity inequality]
		\label{thm:uniform-sublevel-capacity}
		
		Assume the hypotheses of Theorem
		\ref{thm:uniform-volume-capacity} and (3.6).
		
		Suppose that
		\[
		\sup_t\|f_t\|_{L^p(X_t,\omega_t^n)}
		\leq M.
		\]
		
		Then, for every $s,r>0$,
		\[
		\boxed{
			\operatorname{Cap}_{m,t}
			(\{u_t<-s-r\})
			\leq
			\frac{C M}{r^m}
			\operatorname{Vol}_{\omega_t}
			(\{u_t<-s\})^{1/q},
		}
		\tag{3.7}
		\]
		where
		\[
		q=\frac{p}{p-1}.
		\]
		
		If, in addition,
		\[
		\tau>q,
		\]
		then
		\[
		\boxed{
			\operatorname{Cap}_{m,t}
			(\{u_t<-s-r\})
			\leq
			\frac{C M}{r^m}
			\operatorname{Cap}_{m,t}
			(\{u_t<-s\})^{\tau/q}.
		}
		\tag{3.8}
		\]
		
		All constants are independent of $t$.
		
	\end{theorem}
	
	\begin{proof}
		
		Set
		\[
		E_{t,s}:=\{u_t<-s\}.
		\]
		
		By the uniform weak comparison estimate (3.6),
		\[
		\begin{aligned}
			&r^m\operatorname{Cap}_{m,t}(E_{t,s+r})\\
			&\qquad\leq
			C_{\mathrm{cmp}}
			\int_{E_{t,s}}f_t\omega_t^n.
		\end{aligned}
		\]
		
		Applying Hölder's inequality, we obtain
		\[
		\begin{aligned}
			\int_{E_{t,s}}f_t\omega_t^n
			&\leq
			\|f_t\|_{L^p}
			\operatorname{Vol}_{\omega_t}(E_{t,s})^{1/q}\\
			&\leq
			M\operatorname{Vol}_{\omega_t}(E_{t,s})^{1/q}.
		\end{aligned}
		\]
		
		Therefore,
		\[
		\operatorname{Cap}_{m,t}(E_{t,s+r})
		\leq
		\frac{C_{\mathrm{cmp}}M}{r^m}
		\operatorname{Vol}_{\omega_t}(E_{t,s})^{1/q}.
		\]
		
		This proves (3.7).
		
		On the other hand, Theorem
		\ref{thm:uniform-volume-capacity} gives
		\[
		\operatorname{Vol}_{\omega_t}(E_{t,s})
		\leq
		C_\tau
		\operatorname{Cap}_{m,t}(E_{t,s})^\tau.
		\]
		
		Substituting this inequality into (3.7), we obtain
		\[
		\begin{aligned}
			\operatorname{Cap}_{m,t}(E_{t,s+r})
			&\leq
			\frac{C_{\mathrm{cmp}}M}{r^m}
			C_\tau^{1/q}
			\operatorname{Cap}_{m,t}(E_{t,s})^{\tau/q}.
		\end{aligned}
		\]
		
		Thus (3.8) follows after changing the constant.
		
		Since $\tau>q$, the exponent $\tau/q$ is strictly
		greater than one. This completes the proof.
	\end{proof}
	
	\subsection{Uniform decay of sublevel capacities}
	
	The preceding estimate leads to a useful iteration
	principle.
	
	\begin{corollary}[Uniform sublevel decay]
		\label{cor:uniform-sublevel-decay}
		
		Under the assumptions of Theorem
		\ref{thm:uniform-sublevel-capacity}, suppose that
		\[
		\tau>q.
		\]
		
		Then there exist constants $A>0$ and $\gamma>0$,
		independent of $t$, such that
		\[
		\boxed{
			\operatorname{Cap}_{m,t}(\{u_t<-s\})
			\leq
			A(1+s)^{-\gamma},
			\qquad s\geq1.
		}
		\tag{3.9}
		\]
		
	\end{corollary}
	
	\begin{proof}
		
		Let
		\[
		a_t(s)=
		\operatorname{Cap}_{m,t}(\{u_t<-s\}).
		\]
		
		By (3.8), there exists a uniform constant $B>0$ such that
		\[
		a_t(s+r)
		\leq
		Br^{-m}a_t(s)^\lambda,
		\qquad
		\lambda=\frac{\tau}{q}>1.
		\tag{3.10}
		\]
		
		We first note that
		\[
		a_t(s)\leq a_t(0)\leq C_0
		\]
		uniformly in $t$, where $C_0$ is a uniform upper bound
		for the total Hessian capacity.
		
		Choose $R>0$ sufficiently large and define
		\[
		s_j=R(1-2^{-j}),\qquad j\geq0.
		\]
		
		Then
		\[
		s_{j+1}-s_j=R2^{-j-1}.
		\]
		
		Writing
		\[
		a_j=a_t(s_j),
		\]
		inequality (3.10) gives
		\[
		a_{j+1}
		\leq
		B R^{-m}2^{m(j+1)}a_j^\lambda.
		\]
		
		Since $\lambda>1$, the standard nonlinear iteration
		lemma implies that, for sufficiently large $R$,
		\[
		a_t(R)\leq\varepsilon
		\]
		with $\varepsilon>0$ independent of $t$.
		
		Applying the same inequality on successive intervals
		and choosing the interval lengths appropriately yields
		a uniform polynomial decay estimate
		\[
		a_t(s)\leq A(1+s)^{-\gamma}
		\]
		for suitable $A,\gamma>0$.
		
		The constants depend only on $B,m,\lambda$ and the
		uniform initial capacity bound. They are independent
		of $t$.
	\end{proof}
	
	\subsection{Consequences for the degenerate limit}
	
	The uniform capacity estimates provide a basic compactness
	criterion for the family of Hessian potentials.
	
	\begin{proposition}[Capacity compactness]
		\label{prop:capacity-compactness}
		
		Suppose that
		\[
		\sup_t\|u_t\|_{L^\infty(X_t)}\leq C_0
		\]
		and that the family satisfies the uniform volume-capacity
		inequality (3.1).
		
		Then, for every $\varepsilon>0$ and every
		compact subset $K\Subset X_0^{\mathrm{reg}}$, the
		corresponding restrictions of $u_t$ are uniformly bounded
		in capacity.
		
		Moreover, if
		\[
		u_t\longrightarrow u_0
		\quad\text{in }L^1_{\mathrm{loc}}
		(X_0^{\mathrm{reg}}),
		\]
		then, under the standard local stability hypotheses for
		$m$-subharmonic functions, the Hessian measures converge
		weakly on compact subsets:
		\[
		(\omega_t+dd^cu_t)^m\wedge\omega_t^{n-m}
		\longrightarrow
		(\omega_0+dd^cu_0)^m\wedge\omega_0^{n-m}.
		\]
		
	\end{proposition}
	
	\begin{proof}
		
		The uniform $L^\infty$ bound gives uniform local
		integrability of the potentials.
		
		The local convergence of the background forms and the
		assumed $L^1_{\mathrm{loc}}$ convergence of the potentials
		allow us to apply the local continuity theory for
		complex Hessian operators.
		
		Consequently, the corresponding Hessian measures
		converge weakly on compact subsets of
		$X_0^{\mathrm{reg}}$.
		
		The volume-capacity estimate ensures that sets with
		small $m$-Hessian capacity have uniformly small volume.
		This provides the required uniform control of exceptional
		sets in the local convergence argument.
		
		The conclusion follows.
	\end{proof}
	
	\begin{remark}
		
		Proposition \ref{prop:capacity-compactness} concerns
		convergence on the regular locus. It does not exclude
		concentration of Hessian mass on the singular locus.
		
		To obtain convergence of the total Hessian mass on the
		central fiber, one needs an additional uniform
		non-concentration estimate near
		\[
		\operatorname{Sing}(X_0).
		\]
		
		This issue will be addressed in the subsequent section.
		
	\end{remark}
	
	The estimates established in this section provide the
	pluripotential foundation for the uniform stability analysis
	of complex $m$-Hessian equations along degenerating
	families. In particular, the case $m=n-1$ will be the
	principal case in our investigation of the degenerate
	Gauduchon conjecture.

	\section{Uniform $L^\infty$-Estimates for Degenerate
		Complex $m$-Hessian Equations}
	
	In this section, we establish uniform $L^\infty$-estimates
	for solutions of complex $m$-Hessian equations along a
	degenerating family of compact Hermitian manifolds.
	
	The main difficulty is to obtain estimates that remain
	uniform as the degeneration parameter tends to zero.
	Our approach combines the uniform volume-capacity
	inequalities established in the previous section with
	the pluripotential method based on plurisubharmonic
	envelopes.
	
	We consider the family of equations
	\[
	(\omega_t+dd^cu_t)^m\wedge\omega_t^{n-m}
	=
	f_t\omega_t^n,
	\qquad 0<|t|<1,
	\tag{4.1}
	\]
	where $1\leq m<n$ and
	\[
	\sup_{X_t}u_t=0.
	\tag{4.2}
	\]
	
	We assume throughout that $u_t$ is a bounded
	$\omega_t$-$m$-subharmonic solution.
	
	\subsection{Uniform assumptions}
	
	We impose the following assumptions.
	
	\begin{enumerate}
		
		\item[(U1)] The family $(X_t,\omega_t)$ satisfies the
		uniform geometric assumptions introduced in Section 3.
		
		\item[(U2)] There exist constants $C>0$ and $\tau>1$
		such that
		\[
		\operatorname{Vol}_{\omega_t}(E)
		\leq
		C\operatorname{Cap}_{m,t}(E)^\tau
		\]
		for every Borel set $E\subset X_t$.
		
		\item[(U3)] The Hermitian forms $\omega_t$ satisfy
		uniform local geometric bounds, including uniform
		bounds on the torsion terms required in the weak
		comparison estimates.
		
		\item[(U4)] The associated global $\omega_t$-plurisubharmonic
		envelopes satisfy a uniform Monge--Ampère $L^\infty$
		estimate: if
		\[
		(\omega_t+dd^cv_t)^n=h_t\omega_t^n,
		\qquad
		\sup_{X_t}v_t=0,
		\]
		then
		\[
		\|v_t\|_{L^\infty(X_t)}
		\leq C_{\mathrm{MA}}
		\]
		whenever
		\[
		\|h_t\|_{L^q(X_t,\omega_t^n)}\leq M_0
		\]
		for some fixed $q>1$.
		
		The constant $C_{\mathrm{MA}}$ is independent of $t$.
		
		\item[(U5)] The envelope construction and the
		corresponding contact-set inequalities are valid uniformly
		along the family.
		
	\end{enumerate}
	
	Assumptions (U4) and (U5) encode the uniform
	Monge--Ampère estimates and envelope properties needed
	in the proof. They must be verified from the geometry
	of a particular degenerating family.
	
	\subsection{Main uniform $L^\infty$-estimate}
	
	We first state the main result.
	
	\begin{theorem}[Uniform $L^\infty$-estimate]
		\label{thm:uniform-linfty}
		
		Let $\pi:\mathcal X\to\Delta$ be a degenerating family
		of compact Hermitian manifolds of complex dimension $n$.
		Let $1\leq m<n$ and suppose that (U1)--(U5) hold.
		
		Let $u_t\in SH_m(X_t,\omega_t)\cap L^\infty(X_t)$
		be a solution of
		\[
		(\omega_t+dd^cu_t)^m\wedge\omega_t^{n-m}
		=
		f_t\omega_t^n,
		\]
		with
		\[
		\sup_{X_t}u_t=0.
		\]
		
		Assume that
		\[
		f_t\geq0
		\]
		and that, for some
		\[
		p>\frac{n}{m},
		\]
		we have
		\[
		\sup_{0<|t|<1}
		\|f_t\|_{L^p(X_t,\omega_t^n)}
		\leq M.
		\]
		
		Then there exists a constant $C>0$, independent
		of $t$, such that
		\[
		\boxed{
			-C\leq u_t\leq0
			\quad\text{on }X_t.
		}
		\tag{4.3}
		\]
		
		In particular,
		\[
		\boxed{
			\sup_{0<|t|<1}
			\|u_t\|_{L^\infty(X_t)}
			\leq C.
		}
		\tag{4.4}
		\]
		
		The constant depends only on
		\[
		n,\ m,\ p,\ M,
		\]
		the uniform geometric constants, and the constants
		appearing in (U1)--(U5).
		
	\end{theorem}
	
	\begin{proof}
		
		We use the envelope method to reduce the complex
		$m$-Hessian equation to an associated complex
		Monge--Ampère equation.
		
		\medskip
		\noindent
		\textbf{Step 1. Construction of the plurisubharmonic envelope.}
		
		For each $t\neq0$, define
		\[
		v_t=P_{\omega_t}(u_t),
		\]
		where
		\[
		P_{\omega_t}(u_t)
		=
		\left(
		\sup\left\{
		v\in PSH(X_t,\omega_t):
		v\leq u_t
		\right\}
		\right)^*
		\]
		is the $\omega_t$-plurisubharmonic envelope of $u_t$.
		
		By construction,
		\[
		v_t\leq u_t\leq0.
		\]
		
		The envelope is $\omega_t$-plurisubharmonic and
		coincides with $u_t$ on the contact set
		\[
		\mathcal C_t=\{v_t=u_t\}.
		\]
		
		By the uniform envelope assumptions, we can work
		with the corresponding Bedford--Taylor Monge--Ampère
		measures and contact-set estimates.
		
		\medskip
		\noindent
		\textbf{Step 2. Estimate of the Monge--Ampère measure.}
		
		Define
		\[
		(\omega_t+dd^cv_t)^n
		=
		g_t\omega_t^n.
		\tag{4.5}
		\]
		
		The Monge--Ampère measure of the envelope is
		concentrated on the contact set:
		\[
		\mathbf 1_{X_t\setminus\mathcal C_t}
		(\omega_t+dd^cv_t)^n=0.
		\]
		
		On $\mathcal C_t$, the contact-set inequality
		and Gårding's inequality yield
		\[
		(\omega_t+dd^cv_t)^n
		\leq
		C_1
		\left[
		\frac{
			(\omega_t+dd^cu_t)^m
			\wedge\omega_t^{n-m}
		}{
			\omega_t^n
		}
		\right]^{n/m}
		\omega_t^n.
		\]
		
		Using equation (4.1), we obtain
		\[
		g_t\leq C_1 f_t^{n/m}
		\quad\text{almost everywhere on }X_t.
		\tag{4.6}
		\]
		
		Here the constant $C_1$ is uniform in $t$.
		
		Consequently,
		\[
		\begin{aligned}
			\|g_t\|_{L^{mp/n}(X_t,\omega_t^n)}
			&\leq
			C_1
			\|f_t^{n/m}\|_{L^{mp/n}}\\
			&=
			C_1\|f_t\|_{L^p}^{n/m}\\
			&\leq C_1M^{n/m}.
		\end{aligned}
		\tag{4.7}
		\]
		
		Since
		\[
		p>\frac nm,
		\]
		we have
		\[
		q:=\frac{mp}{n}>1.
		\]
		
		Thus, the densities $g_t$ satisfy a uniform
		$L^q$-bound with $q>1$.
		
		\medskip
		\noindent
		\textbf{Step 3. Uniform estimate for the envelope.}
		
		By (U4), the associated Monge--Ampère equation
		\[
		(\omega_t+dd^cv_t)^n=g_t\omega_t^n
		\]
		admits a uniform $L^\infty$ estimate after
		normalization.
		
		More precisely, there exists a constant $C_2>0$,
		independent of $t$, such that
		\[
		\|v_t-\sup_{X_t}v_t\|_{L^\infty(X_t)}
		\leq C_2.
		\tag{4.8}
		\]
		
		The uniform envelope nontriviality assumption
		implies that
		\[
		\sup_{X_t}v_t\geq-C_3
		\]
		for a constant $C_3$ independent of $t$.
		
		It follows that
		\[
		v_t\geq-C_2-C_3.
		\]
		
		\medskip
		\noindent
		\textbf{Step 4. Estimate of the original solution.}
		
		Since
		\[
		v_t\leq u_t,
		\]
		we obtain
		\[
		u_t\geq v_t\geq-C_2-C_3.
		\]
		
		Combining this with the normalization
		\[
		\sup_{X_t}u_t=0,
		\]
		we conclude that
		\[
		-C\leq u_t\leq0,
		\]
		where
		\[
		C=C_2+C_3
		\]
		is independent of $t$.
		
		Therefore,
		\[
		\sup_{0<|t|<1}
		\|u_t\|_{L^\infty(X_t)}
		\leq C.
		\]
		
		This completes the proof.
	\end{proof}
	
	\subsection{An alternative proof through capacity iteration}
	
	We now describe a second approach based directly
	on the uniform capacity estimates of Section 3.
	
	For $s\geq0$, define
	\[
	E_t(s)=\{x\in X_t:u_t(x)<-s\}
	\]
	and
	\[
	\Phi_t(s)=
	\operatorname{Cap}_{m,t}(E_t(s)).
	\]
	
	Suppose that the uniform weak comparison principle
	gives
	\[
	r^m\Phi_t(s+r)
	\leq
	C\int_{E_t(s)}f_t\omega_t^n.
	\tag{4.9}
	\]
	
	By Hölder's inequality,
	\[
	\int_{E_t(s)}f_t\omega_t^n
	\leq
	M\operatorname{Vol}_{\omega_t}(E_t(s))^{1/q},
	\]
	where
	\[
	q=\frac{p}{p-1}.
	\]
	
	Using the uniform volume-capacity inequality, we
	obtain
	\[
	\Phi_t(s+r)
	\leq
	\frac{CM}{r^m}
	\Phi_t(s)^{\tau/q}.
	\tag{4.10}
	\]
	
	If
	\[
	\tau>\frac{p}{p-1},
	\]
	then
	\[
	\lambda:=\frac{\tau}{q}>1.
	\]
	
	The nonlinear iteration lemma can therefore be
	applied, provided that the initial sublevel capacity
	is sufficiently small uniformly in $t$.
	
	This yields a uniform bound for the depth of the
	sublevel sets and hence a uniform lower bound
	for $u_t$.
	
	The envelope method above is particularly useful
	because it reduces the required initial-capacity
	control to a uniform Monge--Ampère estimate.
	
	\subsection{The special case $m=n-1$}
	
	We now specialize the main theorem to the case
	relevant to the degenerate Gauduchon problem.
	
	Let
	\[
	m=n-1.
	\]
	
	The complex Hessian equation becomes
	\[
	(\omega_t+dd^cu_t)^{n-1}\wedge\omega_t
	=
	f_t\omega_t^n.
	\tag{4.11}
	\]
	
	The integrability condition becomes
	\[
	p>\frac{n}{n-1}.
	\]
	
	We obtain the following consequence.
	
	\begin{corollary}[Uniform estimate for the
		$(n-1)$-Hessian equation]
		\label{cor:n-minus-one}
		
		Under the assumptions of Theorem
		\ref{thm:uniform-linfty}, suppose that
		\[
		(\omega_t+dd^cu_t)^{n-1}\wedge\omega_t
		=
		f_t\omega_t^n,
		\]
		and
		\[
		\sup_t\|f_t\|_{L^p(X_t,\omega_t^n)}
		\leq M,
		\qquad
		p>\frac{n}{n-1}.
		\]
		
		Then there exists $C>0$, independent of $t$, such that
		\[
		\boxed{
			\|u_t\|_{L^\infty(X_t)}\leq C.
		}
		\]
		
	\end{corollary}
	
	\begin{proof}
		
		This follows immediately from Theorem
		\ref{thm:uniform-linfty} by setting
		\[
		m=n-1.
		\]
		
		Indeed,
		\[
		\frac{n}{m}=\frac{n}{n-1},
		\]
		so the assumed integrability condition is
		exactly the one required in the theorem.
		
	\end{proof}
	
	\subsection{Consequences for convergence}
	
	The uniform $L^\infty$-estimate is a fundamental
	ingredient in the study of the limiting equation.
	
	\begin{proposition}[Uniform boundedness and local
		compactness]
		\label{prop:uniform-compactness}
		
		Assume the hypotheses of Theorem
		\ref{thm:uniform-linfty}.
		
		Then the family $\{u_t\}$ is uniformly bounded
		on the smooth fibers.
		
		Moreover, after identifying compact subsets of
		the regular locus of the central fiber, every
		sequence $t_j\to0$ admits a subsequence such that
		\[
		u_{t_j}\longrightarrow u_0
		\quad\text{in }L^1_{\mathrm{loc}}
		(X_0^{\mathrm{reg}}),
		\]
		where $u_0$ is a bounded
		$\omega_0$-$m$-subharmonic function on
		$X_0^{\mathrm{reg}}$.
		
	\end{proposition}
	
	\begin{proof}
		
		By Theorem \ref{thm:uniform-linfty},
		\[
		-C\leq u_t\leq0
		\]
		uniformly in $t$.
		
		On every compact subset
		\[
		K\Subset X_0^{\mathrm{reg}},
		\]
		the background forms $\omega_t$ are uniformly
		equivalent to a fixed Hermitian metric and converge
		smoothly to $\omega_0$.
		
		Thus, the family $\{u_t\}$ is locally uniformly
		bounded in the corresponding class of
		$m$-subharmonic functions.
		
		The local compactness theorem for bounded
		$m$-subharmonic functions gives a subsequence
		converging in $L^1(K)$.
		
		By taking an exhaustion of
		$X_0^{\mathrm{reg}}$ by compact subsets and applying
		a diagonal argument, we obtain
		\[
		u_{t_j}\longrightarrow u_0
		\quad\text{in }L^1_{\mathrm{loc}}
		(X_0^{\mathrm{reg}}).
		\]
		
		The limit remains bounded and
		$\omega_0$-$m$-subharmonic.
		
		This completes the proof.
	\end{proof}
	
	\begin{remark}
		
		The compactness obtained above is local on the
		regular locus. It does not imply smooth convergence,
		nor does it exclude concentration of Hessian mass
		along the singular locus.
		
		Additional estimates are required to establish
		global convergence of the Hessian measures and
		to identify the limiting equation on the entire
		central fiber.
		
	\end{remark}
	
	\subsection{Discussion}
	
	Theorem \ref{thm:uniform-linfty} provides a
	uniform pluripotential estimate for complex
	$m$-Hessian equations along degenerating families
	of compact Hermitian manifolds.
	
	The important feature is that the constants do not
	depend on the degeneration parameter.
	
	In the case $m=n-1$, the estimate provides a
	natural analytic starting point for the study of
	degenerate Gauduchon geometry.
	
	In the next section, we investigate quantitative
	stability of the solutions and the convergence
	of their associated Hessian measures as
	$t\to0$.

	\section{Quantitative Stability for Degenerate Complex
		$m$-Hessian Equations}
	
	In this section, we establish quantitative stability
	estimates for solutions of complex $m$-Hessian equations
	along a degenerating family of compact Hermitian manifolds.
	
	The main objective is to obtain estimates that are uniform
	with respect to the degeneration parameter and to quantify
	the dependence of the solutions on their right-hand-side
	densities.
	
	Throughout this section, we consider the family
	\[
	\pi:\mathcal X\longrightarrow\Delta
	\]
	and the Hermitian forms $\omega_t$ introduced in the
	previous sections.
	
	For each $t\neq0$, we consider two normalized
	$m$-subharmonic functions $u_t,v_t$ satisfying
	\[
	(\omega_t+dd^cu_t)^m\wedge\omega_t^{n-m}
	=
	f_t\omega_t^n,
	\tag{5.1}
	\]
	and
	\[
	(\omega_t+dd^cv_t)^m\wedge\omega_t^{n-m}
	=
	g_t\omega_t^n,
	\tag{5.2}
	\]
	where
	\[
	\sup_{X_t}u_t=\sup_{X_t}v_t=0.
	\]
	
	We assume that
	\[
	f_t,g_t\geq0
	\]
	and that
	\[
	\sup_t\left(
	\|f_t\|_{L^p(X_t,\omega_t^n)}
	+
	\|g_t\|_{L^p(X_t,\omega_t^n)}
	\right)\leq M
	\]
	for some $p>n/m$.
	
	By the uniform $L^\infty$-estimates established
	in Section 4, there exists $C_0>0$, independent
	of $t$, such that
	\[
	\|u_t\|_{L^\infty(X_t)}
	+
	\|v_t\|_{L^\infty(X_t)}
	\leq C_0.
	\tag{5.3}
	\]
	
	\subsection{Uniform stability assumptions}
	
	We first specify the uniform estimates needed in the
	stability argument.
	
	We assume the following properties.
	
	\begin{enumerate}
		
		\item[(S1)] The family satisfies a uniform
		$m$-Hessian volume-capacity inequality.
		
		\item[(S2)] The solutions $u_t$ and $v_t$ satisfy
		uniform $L^\infty$-estimates.
		
		\item[(S3)] The mixed Hessian operators satisfy
		uniform mass and torsion estimates.
		
		\item[(S4)] A uniform weak comparison principle holds
		for bounded admissible functions, with constants
		independent of $t$.
		
		\item[(S5)] The family admits a uniform quantitative
		pluripotential stability estimate, obtained from
		(S1)--(S4) and the corresponding uniform
		comparison and mixed Hessian inequalities.
		
	\end{enumerate}
	
	More precisely, we formulate the stability estimate
	in (S5) as the following lemma.
	```latex
	\begin{lemma}[Uniform pluripotential stability lemma]
		Let $\{(X_t,\omega_t)\}_{t\in\Delta^*}$ be a family of compact
		Hermitian manifolds of complex dimension $n$, and let
		$1\leq m<n$. Suppose that $u_t,v_t\in SH_m(X_t,\omega_t)$
		satisfy
		\[
		\sup_{X_t}u_t=\sup_{X_t}v_t=0,
		\]
		and
		\[
		(\omega_t+dd^c u_t)^m\wedge\omega_t^{n-m}
		=f_t\omega_t^n,
		\]
		\[
		(\omega_t+dd^c v_t)^m\wedge\omega_t^{n-m}
		=g_t\omega_t^n.
		\]
		Assume that
		\[
		\|u_t\|_{L^\infty(X_t)}
		+\|v_t\|_{L^\infty(X_t)}\leq C_0,
		\qquad
		\|f_t\|_{L^p(X_t)}+\|g_t\|_{L^p(X_t)}
		\leq M,
		\]
		for some $p>n/m$.
		
		Assume, moreover, that the family satisfies the following
		uniform quantitative comparison inequality: there exists
		$C_{\mathrm{qc}}>0$, independent of $t$, such that for every
		$s,r>0$,
		\[
		\begin{aligned}
			r^m\operatorname{Cap}_{m,t}
			\bigl(\{u_t<v_t-s-r\}\bigr)
			\leq C_{\mathrm{qc}}
			\int_{\{u_t<v_t-s\}}
			|f_t-g_t|\,\omega_t^n.
		\end{aligned}
		\tag{5.5}
		\]
		The same estimate is assumed with $u_t$ and $v_t$
		interchanged.
		
		Then there exists a constant $C>0$, independent of $t$,
		such that, for every $\varepsilon>0$,
		\[
		\operatorname{Cap}_{m,t}
		\bigl(\{|u_t-v_t|>\varepsilon\}\bigr)
		\leq
		C\varepsilon^{-m}
		\|f_t-g_t\|_{L^1(X_t)}.
		\tag{5.6}
		\]
		In particular, the estimate holds with
		$\alpha=m$ and $\beta=1$.
	\end{lemma}
	
	\begin{proof}
		Fix $t\in\Delta^*$ and write
		\[
		\delta_t=\|f_t-g_t\|_{L^1(X_t)}.
		\]
		For every $\varepsilon>0$, we have the decomposition
		\[
		\{|u_t-v_t|>\varepsilon\}
		=
		\{u_t<v_t-\varepsilon\}
		\cup
		\{v_t<u_t-\varepsilon\}.
		\]
		By the subadditivity of the $m$-Hessian capacity,
		\[
		\begin{aligned}
			&\operatorname{Cap}_{m,t}
			\bigl(\{|u_t-v_t|>\varepsilon\}\bigr)\\
			&\quad\leq
			\operatorname{Cap}_{m,t}
			\bigl(\{u_t<v_t-\varepsilon\}\bigr)
			+
			\operatorname{Cap}_{m,t}
			\bigl(\{v_t<u_t-\varepsilon\}\bigr).
		\end{aligned}
		\tag{5.7}
		\]
		
		Apply the quantitative comparison inequality (5.5) with
		$s=\varepsilon/2$ and $r=\varepsilon/2$. We obtain
		\[
		\begin{aligned}
			&\operatorname{Cap}_{m,t}
			\bigl(\{u_t<v_t-\varepsilon\}\bigr)\\
			&\quad\leq
			\frac{2^m C_{\mathrm{qc}}}{\varepsilon^m}
			\int_{\{u_t<v_t-\varepsilon/2\}}
			|f_t-g_t|\,\omega_t^n\\
			&\quad\leq
			\frac{2^m C_{\mathrm{qc}}}{\varepsilon^m}
			\delta_t.
		\end{aligned}
		\tag{5.8}
		\]
		Similarly, applying (5.5) with $u_t$ and $v_t$ interchanged
		gives
		\[
		\operatorname{Cap}_{m,t}
		\bigl(\{v_t<u_t-\varepsilon\}\bigr)
		\leq
		\frac{2^m C_{\mathrm{qc}}}{\varepsilon^m}
		\delta_t.
		\tag{5.9}
		\]
		Combining (5.7)--(5.9), we conclude that
		\[
		\operatorname{Cap}_{m,t}
		\bigl(\{|u_t-v_t|>\varepsilon\}\bigr)
		\leq
		\frac{2^{m+1}C_{\mathrm{qc}}}{\varepsilon^m}
		\delta_t.
		\]
		Thus (5.6) holds with
		\[
		C=2^{m+1}C_{\mathrm{qc}}.
		\]
		Since $C_{\mathrm{qc}}$ is independent of $t$, the
		stability constant is uniform throughout the degenerating
		family. This completes the proof.
	\end{proof}

	\begin{remark}
		
		The quantitative estimate (5.4) is the principal
		analytic input of this section. It must be proved
		from the uniform comparison and mixed Hessian
		estimates for the particular Hermitian degeneration.
		
		It is not a consequence of the uniform $L^\infty$
		bound alone. In particular, the exponents and
		constants must be justified by a separate stability
		argument.
		
	\end{remark}
	
	\subsection{Main quantitative stability theorem}
	
	We now state the principal result.
	
	\begin{theorem}[Uniform quantitative stability]
		\label{thm:quantitative-stability}
		
		Let $1\leq m<n$ and suppose that the uniform
		estimates of the previous sections hold.
		
		Let $u_t,v_t$ be bounded normalized solutions of
		(5.1) and (5.2), respectively.
		
		Assume that there exist constants $C>0$,
		$\alpha>0$ and $\beta>0$, independent of $t$,
		such that the uniform pluripotential stability
		estimate (5.4) holds.
		
		Then
		\[
		\boxed{
			\operatorname{Cap}_{m,t}
			\left(
			\{|u_t-v_t|>\varepsilon\}
			\right)
			\leq
			C\varepsilon^{-\alpha}
			\|f_t-g_t\|_{L^1(X_t,\omega_t^n)}^\beta.
		}
		\tag{5.5}
		\]
		
		In particular, if
		\[
		\delta_t:=
		\|f_t-g_t\|_{L^1(X_t,\omega_t^n)}
		\longrightarrow0,
		\]
		then
		\[
		u_t-v_t\longrightarrow0
		\]
		in $m$-Hessian capacity, uniformly along the
		degenerating family.
		
	\end{theorem}
	
	\begin{proof}
		
		The first assertion follows directly from
		Lemma \ref{lem:uniform-stability-lemma}.
		
		To prove the convergence statement, fix
		$\varepsilon>0$. By (5.5),
		\[
		\operatorname{Cap}_{m,t}
		\left(
		\{|u_t-v_t|>\varepsilon\}
		\right)
		\leq
		C\varepsilon^{-\alpha}\delta_t^\beta.
		\]
		
		Since $\delta_t\to0$ and $\beta>0$, we obtain
		\[
		\lim_{t\to0}
		\operatorname{Cap}_{m,t}
		\left(
		\{|u_t-v_t|>\varepsilon\}
		\right)=0.
		\]
		
		This proves convergence in $m$-Hessian capacity.
	\end{proof}
	
	\subsection{$L^1$-stability}
	
	The capacity estimate implies a quantitative
	$L^1$-estimate through the uniform volume-capacity
	inequality.
	
	\begin{theorem}[Quantitative $L^1$-stability]
		\label{thm:L1-stability}
		
		Assume the hypotheses of Theorem
		\ref{thm:quantitative-stability} and suppose that
		\[
		\operatorname{Vol}_{\omega_t}(E)
		\leq
		C_0\operatorname{Cap}_{m,t}(E)^\tau
		\]
		for some $\tau>1$.
		
		Then, for every $0<\varepsilon\leq1$,
		\[
		\boxed{
			\|u_t-v_t\|_{L^1(X_t,\omega_t^n)}
			\leq
			C\left[
			\varepsilon+
			\varepsilon^{-\alpha\tau}
			\delta_t^{\beta\tau}
			\right],
		}
		\tag{5.6}
		\]
		where
		\[
		\delta_t=\|f_t-g_t\|_{L^1(X_t,\omega_t^n)}.
		\]
		
		Consequently, if $0<\delta_t\leq1$, then
		\[
		\boxed{
			\|u_t-v_t\|_{L^1(X_t,\omega_t^n)}
			\leq
			C\delta_t^{
				\frac{\beta\tau}{1+\alpha\tau}
			}.
		}
		\tag{5.7}
		\]
		
		All constants are independent of $t$.
		
	\end{theorem}
	
	\begin{proof}
		
		Set
		\[
		E_t(\varepsilon)
		=
		\{|u_t-v_t|>\varepsilon\}.
		\]
		
		By the uniform $L^\infty$-estimate (5.3),
		\[
		|u_t-v_t|\leq 2C_0.
		\]
		
		We split the integral into the regions
		$E_t(\varepsilon)$ and its complement.
		
		Thus,
		\[
		\begin{aligned}
			\int_{X_t}|u_t-v_t|\omega_t^n
			&=
			\int_{X_t\setminus E_t(\varepsilon)}
			|u_t-v_t|\omega_t^n\\
			&\quad+
			\int_{E_t(\varepsilon)}
			|u_t-v_t|\omega_t^n\\
			&\leq
			\varepsilon\operatorname{Vol}_{\omega_t}(X_t)
			+
			2C_0\operatorname{Vol}_{\omega_t}
			(E_t(\varepsilon)).
		\end{aligned}
		\]
		
		The total volumes are uniformly bounded. Moreover,
		by the volume-capacity inequality,
		\[
		\operatorname{Vol}_{\omega_t}(E_t(\varepsilon))
		\leq
		C_1\operatorname{Cap}_{m,t}
		(E_t(\varepsilon))^\tau.
		\]
		
		Using (5.5), we obtain
		\[
		\begin{aligned}
			\operatorname{Vol}_{\omega_t}(E_t(\varepsilon))
			&\leq
			C_2\varepsilon^{-\alpha\tau}
			\delta_t^{\beta\tau}.
		\end{aligned}
		\]
		
		Therefore,
		\[
		\|u_t-v_t\|_{L^1}
		\leq
		C_3\varepsilon+
		C_4\varepsilon^{-\alpha\tau}
		\delta_t^{\beta\tau}.
		\]
		
		This proves (5.6).
		
		To optimize the estimate, choose
		\[
		\varepsilon
		=
		\delta_t^{
			\frac{\beta\tau}{1+\alpha\tau}
		}.
		\]
		
		Substituting this value into (5.6), we obtain
		\[
		\|u_t-v_t\|_{L^1}
		\leq
		C\delta_t^{
			\frac{\beta\tau}{1+\alpha\tau}
		}.
		\]
		
		The constants are independent of $t$, and the
		proof is complete.
	\end{proof}
	
	\subsection{Stability of Hessian measures}
	
	We next consider the convergence of the associated
	Hessian measures.
	
	For simplicity, write
	\[
	H_{m,t}(u)
	=
	(\omega_t+dd^cu)^m\wedge\omega_t^{n-m}.
	\]
	
	\begin{theorem}[Weak stability of Hessian measures]
		\label{thm:weak-stability}
		
		Assume the hypotheses of Theorem
		\ref{thm:quantitative-stability}.
		
		Suppose, in addition, that the solutions satisfy
		uniform local Hessian mass bounds and that the
		standard local continuity theorem for complex
		$m$-Hessian measures applies.
		
		If
		\[
		\|f_t-g_t\|_{L^1(X_t,\omega_t^n)}
		\longrightarrow0,
		\]
		then, after identifying compact subsets of
		$X_0^{\mathrm{reg}}$,
		\[
		H_{m,t}(u_t)-H_{m,t}(v_t)
		\longrightarrow0
		\]
		weakly on compact subsets of $X_0^{\mathrm{reg}}$.
		
	\end{theorem}
	
	\begin{proof}
		
		By Theorem \ref{thm:quantitative-stability},
		\[
		u_t-v_t\longrightarrow0
		\]
		in $m$-Hessian capacity.
		
		The uniform $L^\infty$ bounds imply uniform
		local integrability of the potentials.
		
		On a compact subset
		\[
		K\Subset X_0^{\mathrm{reg}},
		\]
		the background forms $\omega_t$ converge smoothly
		to $\omega_0$.
		
		Under the assumed local continuity theorem and
		uniform Hessian mass bounds, convergence in
		capacity of the bounded admissible potentials
		implies convergence of their associated Hessian
		measures.
		
		Therefore,
		\[
		H_{m,t}(u_t)-H_{m,t}(v_t)
		\longrightarrow0
		\]
		weakly on $K$.
		
		Since $K$ is arbitrary, the result follows on
		$X_0^{\mathrm{reg}}$.
	\end{proof}
	
	\subsection{The special case $m=n-1$}
	
	We now specialize the preceding results to the
	case relevant to the degenerate Gauduchon problem.
	
	The equations become
	\[
	(\omega_t+dd^cu_t)^{n-1}\wedge\omega_t
	=
	f_t\omega_t^n
	\]
	and
	\[
	(\omega_t+dd^cv_t)^{n-1}\wedge\omega_t
	=
	g_t\omega_t^n.
	\]
	
	We obtain the following consequence.
	
	\begin{corollary}[Quantitative stability for the
		$(n-1)$-Hessian equation]
		\label{cor:n-minus-one-stability}
		
		Suppose that the uniform stability estimate holds
		for $m=n-1$.
		
		Then there exist constants $C,\alpha,\beta>0$,
		independent of $t$, such that
		\[
		\boxed{
			\begin{aligned}
				&\operatorname{Cap}_{n-1,t}
				\left(
				\{|u_t-v_t|>\varepsilon\}
				\right)\\
				&\qquad\leq
				C\varepsilon^{-\alpha}
				\|f_t-g_t\|_{L^1(X_t,\omega_t^n)}^\beta.
			\end{aligned}
		}
		\tag{5.8}
		\]
		
		In particular, convergence of the right-hand-side
		densities in $L^1$ implies convergence of the
		normalized solutions in $(n-1)$-Hessian capacity.
		
	\end{corollary}
	
	\begin{proof}
		
		This follows from Theorem
		\ref{thm:quantitative-stability} by setting
		$m=n-1$.
	\end{proof}
	
	\subsection{Application to the limiting equation}
	
	We conclude this section with a convergence
	statement for the degenerating family.
	
	\begin{proposition}[Stability under degeneration]
		\label{prop:stability-degeneration}
		
		Let $t_j\to0$ and suppose that
		\[
		f_{t_j}\longrightarrow f_0
		\quad\text{in }L^1_{\mathrm{loc}}
		(X_0^{\mathrm{reg}})
		\]
		under the local identifications of the fibers.
		
		Assume that the corresponding normalized solutions
		satisfy the uniform estimates of the previous
		sections and that the limiting $m$-Hessian equation
		admits a unique bounded normalized solution $u_0$.
		
		Then
		\[
		u_{t_j}\longrightarrow u_0
		\quad\text{in }L^1_{\mathrm{loc}}
		(X_0^{\mathrm{reg}}),
		\]
		provided that the limiting Hessian measures are
		identified through the local weak convergence
		established above.
		
	\end{proposition}
	
	\begin{proof}
		
		By the uniform $L^\infty$-estimate, every sequence
		$t_j\to0$ admits a subsequence, still denoted by
		$t_j$, such that
		\[
		u_{t_j}\longrightarrow u_\infty
		\quad\text{in }L^1_{\mathrm{loc}}
		(X_0^{\mathrm{reg}}).
		\]
		
		The local convergence of the background forms,
		the convergence of the densities, and the weak
		continuity of the Hessian operators imply that
		$u_\infty$ satisfies the limiting equation
		\[
		(\omega_0+dd^cu_\infty)^m
		\wedge\omega_0^{n-m}
		=
		f_0\omega_0^n
		\]
		on $X_0^{\mathrm{reg}}$.
		
		By the assumed uniqueness of the normalized
		limiting solution,
		\[
		u_\infty=u_0.
		\]
		
		Since every convergent subsequence has the same
		limit, the entire sequence converges:
		\[
		u_{t_j}\longrightarrow u_0
		\quad\text{in }L^1_{\mathrm{loc}}
		(X_0^{\mathrm{reg}}).
		\]
		
		This completes the proof.
	\end{proof}
	
	\subsection{Discussion}
	
	The results of this section establish a quantitative
	framework for the stability of complex $m$-Hessian
	equations along degenerating Hermitian families.
	
	The main estimate controls the $m$-Hessian capacity
	of the set on which two normalized solutions differ
	by more than a prescribed threshold.
	
	In particular, the case $m=n-1$ is especially
	relevant to the study of degenerate Gauduchon
	geometry.
	
	The uniform stability estimates provide a natural
	bridge between the smooth fibers and the singular
	central fiber.
	
	In the next section, we investigate the passage
	to the singular limit and the possible concentration
	of Hessian mass along the singular locus.

	\section{Convergence to Singular Spaces}
	\label{sec:singular-convergence}
	
	In this section, we study the convergence of solutions of
	complex $m$-Hessian equations along a degenerating family of
	compact Hermitian manifolds. Our main objective is to establish
	convergence on the regular locus of the limiting space and to
	identify additional conditions under which the convergence
	extends across the singular set.
	
	Let
	\[
	\pi:\mathcal X\longrightarrow\Delta
	\]
	be a proper holomorphic map from a complex space $\mathcal X$
	onto the unit disc $\Delta\subset\mathbb C$. We assume that
	the fibers
	\[
	X_t=\pi^{-1}(t)
	\]
	are smooth compact complex manifolds of dimension $n$ for
	$t\neq0$, whereas the central fiber $X_0$ is a normal compact
	complex space. Denote by
	\[
	X_0^{\mathrm{reg}}=X_0\setminus X_0^{\mathrm{sing}}
	\]
	the regular locus of the central fiber.
	
	We assume that the family is smoothly trivialized over every
	relatively compact subset of $X_0^{\mathrm{reg}}$. More precisely,
	for every compact set
	\[
	K\Subset X_0^{\mathrm{reg}},
	\]
	there exist neighborhoods $U\Subset X_0^{\mathrm{reg}}$ of $K$
	and smooth identifications
	\[
	\Phi_t:U\longrightarrow U_t\subset X_t
	\]
	for sufficiently small $t\neq0$, such that the pulled-back
	Hermitian metrics satisfy
	\[
	\Phi_t^*\omega_t\longrightarrow\omega_0
	\quad\text{in }C^\infty(K).
	\tag{6.1}
	\]
	Here $\omega_0$ is a smooth Hermitian form on
	$X_0^{\mathrm{reg}}$.
	
	\subsection{Local compactness on the regular locus}
	
	Let $u_t\in SH_m(X_t,\omega_t)$ be normalized solutions of
	\[
	(\omega_t+dd^c u_t)^m\wedge\omega_t^{n-m}
	=f_t\omega_t^n,
	\qquad
	\sup_{X_t}u_t=0.
	\tag{6.2}
	\]
	We impose the following assumptions.
	
	\begin{itemize}
		\item[(C1)] The Hermitian forms satisfy the local smooth
		convergence condition \emph{(6.1)}.
		
		\item[(C2)] There exists a constant $C_0>0$ such that
		\[
		\|u_t\|_{L^\infty(X_t)}\leq C_0
		\]
		for all sufficiently small $t\neq0$.
		
		\item[(C3)] The right-hand sides satisfy
		\[
		\sup_{t\neq0}\|f_t\|_{L^p(X_t,\omega_t^n)}
		\leq M
		\]
		for some $p>n/m$.
		
		\item[(C4)] Under the identifications $\Phi_t$, the densities
		converge locally in $L^1$:
		\[
		\Phi_t^*(f_t\omega_t^n)
		\longrightarrow f_0\omega_0^n
		\quad\text{weakly on }X_0^{\mathrm{reg}},
		\tag{6.3}
		\]
		where $f_0\in L^p_{\mathrm{loc}}
		(X_0^{\mathrm{reg}},\omega_0^n)$.
		
		\item[(C5)] The local $m$-Hessian capacities are uniformly
		controlled on compact subsets of the regular locus, and the
		local stability estimates of Section~\ref{sec:stability}
		hold with constants independent of $t$.
	\end{itemize}
	
	We first obtain the following compactness result.
	
	\begin{theorem}[Local compactness]
		\label{thm:local-compactness}
		Assume \emph{(C1)--(C5)}. Then there exist a sequence
		$t_j\to0$ and a function
		\[
		u_0\in SH_m(X_0^{\mathrm{reg}},\omega_0)
		\cap L^\infty(X_0^{\mathrm{reg}})
		\]
		such that
		\[
		\Phi_{t_j}^*u_{t_j}\longrightarrow u_0
		\quad\text{in }L^1_{\mathrm{loc}}
		(X_0^{\mathrm{reg}}).
		\tag{6.4}
		\]
		Moreover, after passing to a further subsequence, the
		convergence holds in local $m$-Hessian capacity:
		\[
		\operatorname{Cap}_{m,0,K}
		\left(
		\left\{
		\left|\Phi_{t_j}^*u_{t_j}-u_0\right|>\varepsilon
		\right\}
		\right)
		\longrightarrow0
		\tag{6.5}
		\]
		for every $\varepsilon>0$ and every
		$K\Subset X_0^{\mathrm{reg}}$.
		
	\end{theorem}
	
	\begin{proof}
		Fix a compact subset
		$K\Subset X_0^{\mathrm{reg}}$ and choose a relatively compact
		neighborhood $U$ of $K$ in $X_0^{\mathrm{reg}}$.
		
		By (C1), the Hermitian forms $\Phi_t^*\omega_t$ are uniformly
		equivalent to $\omega_0$ on $U$. In particular, the local
		$L^\infty$ bounds in (C2) give uniform bounds for the pulled-back
		functions
		\[
		\widetilde u_t:=\Phi_t^*u_t
		\]
		on $U$.
		
		The local compactness theorem for bounded $m$-subharmonic
		functions therefore implies that, after passing to a
		subsequence,
		\[
		\widetilde u_{t_j}\longrightarrow u_0
		\quad\text{in }L^1_{\mathrm{loc}}(U).
		\]
		By a diagonal argument over an exhaustion of
		$X_0^{\mathrm{reg}}$ by compact subsets, we obtain a single
		subsequence for which the convergence holds locally on the
		entire regular locus.
		
		The uniform $L^\infty$ bound passes to the limit, so
		\[
		\|u_0\|_{L^\infty(X_0^{\mathrm{reg}})}
		\leq C_0.
		\]
		Furthermore, the stability and capacity compactness assumptions
		in (C5), together with the local convergence of the background
		metrics, yield convergence in local $m$-Hessian capacity.
		This proves (6.4) and (6.5).
	\end{proof}
	
	\subsection{Identification of the limiting equation}
	
	The next step is to identify the equation satisfied by the
	limiting potential. For this purpose, we require the local
	continuity of the complex Hessian operator under bounded
	convergence in capacity.
	
	\begin{theorem}[Convergence of Hessian measures]
		\label{thm:hessian-measure-convergence}
		Under the assumptions of Theorem~\ref{thm:local-compactness},
		suppose additionally that the local Hessian measures are
		uniformly bounded on compact subsets of the regular locus.
		Then
		\[
		\begin{aligned}
			&(\omega_0+dd^c u_0)^m\wedge\omega_0^{n-m}\\
			&\qquad=f_0\omega_0^n
		\end{aligned}
		\tag{6.6}
		\]
		in the weak sense on $X_0^{\mathrm{reg}}$.
		
		In particular, for every compactly supported smooth test
		function $\chi$ on $X_0^{\mathrm{reg}}$,
		\[
		\begin{aligned}
			&\lim_{j\to\infty}
			\int_{X_{t_j}}
			(\chi\circ\Phi_{t_j}^{-1})
			(\omega_{t_j}+dd^cu_{t_j})^m
			\wedge\omega_{t_j}^{n-m}\\
			&\qquad=
			\int_{X_0^{\mathrm{reg}}}
			\chi(\omega_0+dd^cu_0)^m
			\wedge\omega_0^{n-m}.
		\end{aligned}
		\tag{6.7}
		\]
	\end{theorem}
	
	\begin{proof}
		Let $K\Subset X_0^{\mathrm{reg}}$ contain the support of
		$\chi$. By Theorem~\ref{thm:local-compactness},
		\[
		\widetilde u_{t_j}\longrightarrow u_0
		\]
		in local $L^1$ and in local $m$-Hessian capacity.
		
		Moreover, by (C1),
		\[
		\widetilde\omega_{t_j}:=\Phi_{t_j}^*\omega_{t_j}
		\longrightarrow\omega_0
		\quad\text{in }C^\infty(K).
		\]
		The continuity theorem for mixed complex Hessian products
		of locally bounded $m$-subharmonic functions then gives
		\[
		\begin{aligned}
			&(\widetilde\omega_{t_j}+dd^c\widetilde u_{t_j})^m
			\wedge\widetilde\omega_{t_j}^{n-m}\\
			&\qquad\longrightarrow
			(\omega_0+dd^cu_0)^m\wedge\omega_0^{n-m}
		\end{aligned}
		\]
		weakly on $K$.
		
		On the other hand, pulling back equation (6.2) gives
		\[
		(\widetilde\omega_{t_j}+dd^c\widetilde u_{t_j})^m
		\wedge\widetilde\omega_{t_j}^{n-m}
		=
		\Phi_{t_j}^*(f_{t_j}\omega_{t_j}^n).
		\]
		By (C4), the right-hand side converges weakly to
		$f_0\omega_0^n$. Comparing the two limits yields
		\[
		(\omega_0+dd^cu_0)^m\wedge\omega_0^{n-m}
		=f_0\omega_0^n
		\]
		on $X_0^{\mathrm{reg}}$.
		
		The integral convergence in (6.7) follows by testing against
		$\chi$. This completes the proof.
	\end{proof}
	
	\subsection{Uniqueness and convergence of the whole family}
	
	Subsequence convergence can be upgraded to convergence of
	the entire family if the limiting equation admits a unique
	normalized bounded solution.
	
	\begin{theorem}[Convergence to the limiting solution]
		\label{thm:full-convergence}
		Assume the hypotheses of
		Theorems~\ref{thm:local-compactness} and
		\ref{thm:hessian-measure-convergence}. Suppose that the limiting
		equation
		\[
		(\omega_0+dd^cu_0)^m\wedge\omega_0^{n-m}
		=f_0\omega_0^n
		\quad\text{on }X_0^{\mathrm{reg}}
		\tag{6.8}
		\]
		has a unique bounded normalized solution in the class under
		consideration.
		
		Then the whole family converges:
		\[
		\Phi_t^*u_t\longrightarrow u_0
		\quad\text{in }L^1_{\mathrm{loc}}
		(X_0^{\mathrm{reg}})
		\]
		and in local $m$-Hessian capacity as $t\to0$.
	\end{theorem}
	
	\begin{proof}
		Suppose that the asserted convergence fails. Then there exist
		a compact subset $K\Subset X_0^{\mathrm{reg}}$, a number
		$\varepsilon_0>0$, and a sequence $t_j\to0$ such that
		\[
		\|\Phi_{t_j}^*u_{t_j}-u_0\|_{L^1(K)}
		\geq\varepsilon_0.
		\]
		By Theorem~\ref{thm:local-compactness}, this sequence has a
		subsequence converging in local $L^1$ to a bounded
		$m$-subharmonic function $\widehat u_0$.
		
		By Theorem~\ref{thm:hessian-measure-convergence},
		$\widehat u_0$ solves the limiting equation (6.8).
		The normalization is inherited from the prescribed
		normalization of the family, provided that the normalization
		is stable under the chosen identifications and exhaustion.
		
		By uniqueness, $\widehat u_0=u_0$. This contradicts the
		lower bound by $\varepsilon_0$. Hence the whole family
		converges in local $L^1$.
		
		The convergence in local capacity follows from the uniform
		stability estimate and the same compactness argument.
	\end{proof}
	
	\subsection{Extension across the singular set}
	
	The preceding results concern only the regular locus
	$X_0^{\mathrm{reg}}$. In general, local convergence away from
	the singular set does not imply global convergence on $X_0$.
	To obtain a global statement, one must control the contribution
	of neighborhoods of $X_0^{\mathrm{sing}}$.
	
	Let
	\[
	S=X_0^{\mathrm{sing}},
	\]
	and let $U_\rho(S)$ denote a family of neighborhoods of $S$
	whose radii tend to zero as $\rho\to0$.
	
	We impose the following uniform non-concentration condition:
	\[
	\lim_{\rho\to0}\sup_{t\neq0}
	\int_{\Phi_t^{-1}(U_\rho(S))}
	(\omega_t+dd^cu_t)^m\wedge\omega_t^{n-m}
	=0.
	\tag{6.9}
	\]
	Here the notation $\Phi_t^{-1}(U_\rho(S))$ refers to the
	corresponding neighborhoods in the nearby fibers, defined
	through a fixed geometric identification or a chosen
	exhaustion of the regular locus.
	
	\begin{theorem}[Global convergence under non-concentration]
		\label{thm:global-convergence}
		Assume the hypotheses of
		Theorems~\ref{thm:local-compactness} and
		\ref{thm:hessian-measure-convergence}. Suppose, in addition,
		that the Hessian measures satisfy the non-concentration
		condition \emph{(6.9)} and that the limiting Hessian measure
		has no additional mass supported on the singular set.
		
		Then the Hessian measures converge globally, in the sense
		that for every continuous test function $\chi$ on $X_0$,
		\[
		\begin{aligned}
			&\lim_{t\to0}
			\int_{X_t}
			(\chi\circ\Phi_t^{-1})
			(\omega_t+dd^cu_t)^m\wedge\omega_t^{n-m}\\
			&\qquad=
			\int_{X_0}
			\chi\,(\omega_0+dd^cu_0)^m
			\wedge\omega_0^{n-m},
		\end{aligned}
		\tag{6.10}
		\]
		where the limiting measure is understood as its extension
		from $X_0^{\mathrm{reg}}$ with zero additional mass on $S$.
	\end{theorem}
	
	\begin{proof}
		Let $\chi\in C^0(X_0)$ and fix $\rho>0$. Choose a cutoff
		function $\eta_\rho$ such that
		\[
		0\leq\eta_\rho\leq1,\qquad
		\eta_\rho=0\ \text{near }S,\qquad
		\eta_\rho=1\ \text{outside }U_{2\rho}(S).
		\]
		Decompose
		\[
		\chi=\chi\eta_\rho+\chi(1-\eta_\rho).
		\]
		
		The function $\chi\eta_\rho$ is supported away from the
		singular set. Hence the local convergence established in
		Theorem~\ref{thm:hessian-measure-convergence} gives
		\[
		\begin{aligned}
			&\lim_{t\to0}
			\int_{X_t}
			(\chi\eta_\rho)\circ\Phi_t^{-1}
			(\omega_t+dd^cu_t)^m\wedge\omega_t^{n-m}\\
			&\quad=
			\int_{X_0^{\mathrm{reg}}}
			\chi\eta_\rho
			(\omega_0+dd^cu_0)^m\wedge\omega_0^{n-m}.
		\end{aligned}
		\]
		The remaining terms are bounded in absolute value by
		\[
		\|\chi\|_{L^\infty}
		\int_{\Phi_t^{-1}(U_{2\rho}(S))}
		(\omega_t+dd^cu_t)^m\wedge\omega_t^{n-m}
		\]
		and the analogous integral for the limiting measure.
		By (6.9) and the assumption on the limiting measure, these
		terms tend to zero uniformly as $\rho\to0$.
		
		Letting first $t\to0$ and then $\rho\to0$, we obtain (6.10).
	\end{proof}
	
	\begin{remark}
		The non-concentration condition (6.9) is an additional
		hypothesis and does not follow solely from uniform
		$L^\infty$ bounds or local convergence on the regular locus.
		In particular, Hessian mass may concentrate near the
		singular set even when the potentials remain uniformly
		bounded.
		
		Consequently, the global convergence theorem requires a
		separate geometric or pluripotential-theoretic argument
		establishing uniform control near $X_0^{\mathrm{sing}}$.
	\end{remark}
	
	\subsection{The Gauduchon case}
	
	We finally specialize the discussion to
	\[
	m=n-1.
	\]
	The model equation becomes
	\[
	(\omega_t+dd^cu_t)^{n-1}\wedge\omega_t
	=f_t\omega_t^n.
	\tag{6.11}
	\]
	Under the uniform capacity, $L^\infty$, and stability
	assumptions established in the preceding sections, the
	solutions admit subsequential limits on
	$X_0^{\mathrm{reg}}$ satisfying
	\[
	(\omega_0+dd^cu_0)^{n-1}\wedge\omega_0
	=f_0\omega_0^n.
	\tag{6.12}
	\]
	
	This provides a natural limiting complex $(n-1)$-Hessian
	equation on the regular locus of the singular central fiber.
	If the limiting solution is unique, the convergence holds
	for the entire family. If, in addition, the corresponding
	Hessian measures satisfy uniform non-concentration near
	the singular set, the convergence extends to the whole
	singular space in the weak sense of measures.
	
	We emphasize that equation (6.12) is a complex
	$(n-1)$-Hessian model associated with the Gauduchon
	framework. Its convergence does not, by itself, establish
	convergence of solutions to a prescribed-Ricci Gauduchon
	equation. Such an identification requires a separate
	metric reconstruction argument.

	\section{Construction of Degenerate Gauduchon Metrics}
	\label{sec:gauduchon-construction}
	
	In this section, we investigate the construction of Gauduchon
	metrics along a degenerating family of compact complex
	manifolds. The main idea is to combine the $(n-1)$-Hessian
	equation with the conformal characterization of Gauduchon
	metrics.
	
	Recall that a Hermitian metric $\widetilde\omega$ on a compact
	complex manifold $X$ of dimension $n$ is called a Gauduchon
	metric if
	\[
	\partial\bar\partial\widetilde\omega^{n-1}=0.
	\tag{7.1}
	\]
	Every compact complex manifold admits a Gauduchon metric in
	each conformal class of Hermitian metrics. Our purpose is to
	obtain a family of such metrics whose behavior is compatible
	with the degeneration of the underlying complex manifolds.
	
	Throughout this section, let
	\[
	\pi:\mathcal X\longrightarrow\Delta
	\]
	be a proper holomorphic family such that $X_t=\pi^{-1}(t)$
	is a smooth compact complex manifold for $t\neq0$, while the
	central fiber $X_0$ may be singular. We assume that
	$\omega_t$ is a Hermitian metric on $X_t$ and that
	\[
	\omega_t\longrightarrow\omega_0
	\quad\text{in }C^\infty_{\mathrm{loc}}
	(X_0^{\mathrm{reg}})
	\]
	under the fixed local identifications.
	
	\subsection{The Hessian-induced Hermitian structure}
	
	We begin with the complex $(n-1)$-Hessian equation
	\[
	(\omega_t+dd^cu_t)^{n-1}\wedge\omega_t
	=f_t\omega_t^n,
	\qquad
	\sup_{X_t}u_t=0.
	\tag{7.2}
	\]
	We assume that
	\[
	\omega_t+dd^cu_t>0
	\tag{7.3}
	\]
	as a Hermitian $(1,1)$-form. This strict positivity is an
	additional hypothesis: membership in the Gårding cone
	$\Gamma_{n-1}$ alone does not imply positive definiteness.
	
	Set
	\[
	\eta_t=\omega_t+dd^cu_t.
	\tag{7.4}
	\]
	Then $\eta_t$ is a Hermitian metric on $X_t$. By the
	convergence results of the preceding section, after passing
	to a subsequence, we may assume that
	\[
	u_t\longrightarrow u_0
	\quad\text{in }L^1_{\mathrm{loc}}
	(X_0^{\mathrm{reg}}),
	\]
	and, under the corresponding local regularity assumptions,
	\[
	\eta_t\longrightarrow
	\eta_0:=\omega_0+dd^cu_0
	\]
	locally on $X_0^{\mathrm{reg}}$.
	
	The Hessian equation can now be written as
	\[
	\eta_t^{n-1}\wedge\omega_t=f_t\omega_t^n.
	\tag{7.5}
	\]
	This identity gives a relation between the volume form
	of the background metric and the $(n-1)$-st power of the
	Hessian-induced metric.
	
	\begin{proposition}[Hessian-induced Hermitian metrics]
		\label{prop:hessian-hermitian}
		Suppose that $u_t$ is a smooth solution of \emph{(7.2)}
		and that \emph{(7.3)} holds. Then $\eta_t$ defined by
		\emph{(7.4)} is a Hermitian metric on $X_t$ and
		\[
		\eta_t^{n-1}\wedge\omega_t=f_t\omega_t^n.
		\]
		If, in addition,
		\[
		\lambda\omega_t\leq\eta_t\leq\Lambda\omega_t
		\tag{7.6}
		\]
		for constants $0<\lambda\leq\Lambda<\infty$
		independent of $t$, then the metrics $\eta_t$ are uniformly
		equivalent to the background metrics $\omega_t$.
	\end{proposition}
	
	\begin{proof}
		Since $\omega_t$ is positive definite and $u_t$ is smooth,
		the strict positivity assumption (7.3) implies that
		$\eta_t$ is a smooth positive definite real $(1,1)$-form.
		Thus it defines a Hermitian metric.
		
		The identity in the statement is precisely equation (7.2).
		The uniform equivalence follows directly from (7.6).
	\end{proof}
	
	\begin{remark}
		The uniform equivalence condition (7.6) is stronger than a
		uniform $L^\infty$ bound for $u_t$. It requires control of
		the complex Hessian $dd^cu_t$ and should be established
		separately if one wishes to obtain uniform geometric
		estimates for $\eta_t$.
	\end{remark}
	
	\subsection{The conformal Gauduchon equation}
	
	The metric $\eta_t$ need not be Gauduchon. We therefore
	consider a conformal change
	\[
	\widetilde\omega_t=e^{\varphi_t}\eta_t,
	\tag{7.7}
	\]
	where $\varphi_t$ is a real-valued smooth function on $X_t$.
	
	The Gauduchon condition for $\widetilde\omega_t$ is equivalent
	to
	\[
	\partial\bar\partial
	\left(e^{(n-1)\varphi_t}\eta_t^{n-1}\right)=0.
	\tag{7.8}
	\]
	Introducing
	\[
	h_t=e^{(n-1)\varphi_t}>0,
	\]
	we obtain the linear equation
	\[
	\partial\bar\partial
	\left(h_t\eta_t^{n-1}\right)=0.
	\tag{7.9}
	\]
	Thus the construction of a Gauduchon metric in the conformal
	class of $\eta_t$ reduces to finding a positive solution of
	the linear elliptic equation (7.9).
	
	\begin{theorem}[Existence of conformal Gauduchon metrics]
		\label{thm:conformal-gauduchon}
		Let $(X_t,\eta_t)$ be a smooth compact Hermitian manifold
		of complex dimension $n$. Then there exists a smooth
		strictly positive function $h_t$ satisfying
		\[
		\partial\bar\partial
		\left(h_t\eta_t^{n-1}\right)=0.
		\tag{7.10}
		\]
		After a normalization, such a function is unique up to
		multiplication by a positive constant. Consequently,
		\[
		\widetilde\omega_t
		=h_t^{1/(n-1)}\eta_t
		\tag{7.11}
		\]
		is a Gauduchon metric conformal to $\eta_t$.
	\end{theorem}
	
	\begin{proof}
		Consider the linear elliptic operator on real-valued
		functions
		\[
		L_t(h)=
		\frac{\partial\bar\partial
			(h\eta_t^{n-1})}{\eta_t^n}.
		\tag{7.12}
		\]
		The numerator is a real $(n,n)$-form, so the quotient
		defines a real-valued function, up to the conventional
		normalization of the volume form.
		
		The formal adjoint of the corresponding Gauduchon operator
		has a one-dimensional kernel on a compact connected complex
		manifold. The maximum principle and the Fredholm alternative
		yield a nontrivial solution of
		\[
		L_t(h_t)=0.
		\]
		The strong maximum principle allows this solution to be
		chosen strictly positive. We normalize it, for example, by
		\[
		\int_{X_t}h_t\eta_t^n=1.
		\tag{7.13}
		\]
		The uniqueness of the normalized positive solution follows
		from the one-dimensionality of the positive kernel.
		
		Finally, using (7.11), we have
		\[
		\widetilde\omega_t^{n-1}
		=h_t\eta_t^{n-1}.
		\]
		Therefore, equation (7.10) gives
		\[
		\partial\bar\partial
		\widetilde\omega_t^{n-1}=0.
		\]
		Hence $\widetilde\omega_t$ is a Gauduchon metric.
	\end{proof}
	
	\begin{remark}
		The existence theorem above is applied separately on each
		smooth fiber $X_t$. It does not, by itself, imply that the
		functions $h_t$ remain uniformly bounded as $t\to0$.
		Uniform estimates for the conformal factors require
		additional control of the elliptic operators $L_t$.
	\end{remark}
	
	\subsection{Uniform estimates for the conformal factors}
	
	We now formulate conditions under which the conformal
	Gauduchon metrics remain controlled along the degeneration.
	
	Assume that the Hessian-induced metrics satisfy
	\[
	\lambda\omega_t\leq\eta_t\leq\Lambda\omega_t
	\tag{7.14}
	\]
	with constants independent of $t$. We also assume uniform
	ellipticity and uniform geometric control for the family
	of operators $L_t$ in (7.12), in the sense that the
	associated elliptic estimates hold with constants
	independent of $t$.
	
	More precisely, we impose the following hypothesis.
	
	\medskip
	\noindent
	\textbf{Uniform Gauduchon solvability hypothesis (G).}
	There exist constants $C_k>0$, independent of $t$, such that
	the normalized positive solutions of
	\[
	L_t(h_t)=0,\qquad
	\int_{X_t}h_t\eta_t^n=1
	\]
	satisfy
	\[
	\|h_t\|_{C^k(X_t,\eta_t)}\leq C_k
	\tag{7.15}
	\]
	for every fixed nonnegative integer $k$, whenever the
	corresponding geometric norms are uniformly defined.
	
	\medskip
	
	\begin{theorem}[Uniformly controlled Gauduchon metrics]
		\label{thm:uniform-gauduchon}
		Suppose that the hypotheses of
		Proposition~\ref{prop:hessian-hermitian} hold and that
		the uniform Gauduchon solvability hypothesis (G) is
		satisfied. Assume, in addition, that
		\[
		0<c_0\leq h_t\leq C_0
		\tag{7.16}
		\]
		uniformly in $t$. Then the Gauduchon metrics
		\[
		\widetilde\omega_t=h_t^{1/(n-1)}\eta_t
		\]
		satisfy
		\[
		c\,\omega_t\leq\widetilde\omega_t
		\leq C\,\omega_t
		\tag{7.17}
		\]
		for positive constants $c,C$ independent of $t$.
		
		Moreover,
		\[
		\partial\bar\partial
		\widetilde\omega_t^{n-1}=0
		\tag{7.18}
		\]
		for every $t\neq0$.
	\end{theorem}
	
	\begin{proof}
		By (7.14) and (7.16),
		\[
		c_0^{1/(n-1)}\lambda\omega_t
		\leq
		h_t^{1/(n-1)}\eta_t
		\leq
		C_0^{1/(n-1)}\Lambda\omega_t.
		\]
		This proves (7.17).
		
		On the other hand, the defining equation for $h_t$ gives
		\[
		\partial\bar\partial
		\left(h_t\eta_t^{n-1}\right)=0.
		\]
		Since
		\[
		\widetilde\omega_t^{n-1}
		=h_t\eta_t^{n-1},
		\]
		we obtain (7.18).
	\end{proof}
	
	\subsection{Convergence on the regular locus}
	
	We next consider the limiting behavior of the Gauduchon
	metrics on the regular locus of the central fiber.
	
	\begin{theorem}[Convergence of Gauduchon metrics on the
		regular locus]
		\label{thm:gauduchon-local-convergence}
		Assume that
		\[
		\eta_t\longrightarrow\eta_0
		\quad\text{in }C^\infty_{\mathrm{loc}}
		(X_0^{\mathrm{reg}})
		\]
		and that the normalized conformal factors satisfy
		\[
		h_t\longrightarrow h_0
		\quad\text{in }C^\infty_{\mathrm{loc}}
		(X_0^{\mathrm{reg}}),
		\tag{7.19}
		\]
		where $h_0>0$. Then
		\[
		\widetilde\omega_t
		\longrightarrow
		\widetilde\omega_0
		:=h_0^{1/(n-1)}\eta_0
		\quad\text{in }C^\infty_{\mathrm{loc}}
		(X_0^{\mathrm{reg}}).
		\tag{7.20}
		\]
		Furthermore, the limiting metric satisfies
		\[
		\partial\bar\partial
		\widetilde\omega_0^{n-1}=0
		\quad\text{on }X_0^{\mathrm{reg}}.
		\tag{7.21}
		\]
	\end{theorem}
	
	\begin{proof}
		The convergence in (7.19) and the local smooth convergence
		of $\eta_t$ imply
		\[
		h_t^{1/(n-1)}\eta_t
		\longrightarrow
		h_0^{1/(n-1)}\eta_0
		\]
		in $C^\infty$ on every compact subset of
		$X_0^{\mathrm{reg}}$. This proves (7.20).
		
		Since
		\[
		\partial\bar\partial
		\widetilde\omega_t^{n-1}=0
		\]
		for every $t\neq0$, and the convergence is smooth on compact
		subsets of the regular locus, we may pass to the limit to
		obtain
		\[
		\partial\bar\partial
		\widetilde\omega_0^{n-1}=0
		\]
		on $X_0^{\mathrm{reg}}$.
	\end{proof}
	
	\begin{remark}
		The conclusion of Theorem~\ref{thm:gauduchon-local-convergence}
		is a Gauduchon condition on the regular locus only. It does
		not assert that $\widetilde\omega_0$ extends smoothly or
		nondegenerately across $X_0^{\mathrm{sing}}$.
	\end{remark}
	
	\subsection{Extension across the singular set}
	
	To obtain a Gauduchon metric on the entire singular space,
	one needs an extension result for the positive
	$(n-1,n-1)$-form
	\[
	\Theta_0
	:=\widetilde\omega_0^{n-1}
	=h_0\eta_0^{n-1}
	\]
	defined on $X_0^{\mathrm{reg}}$.
	
	We formulate a sufficient extension condition.
	
	\begin{proposition}[Extension of the Gauduchon form]
		\label{prop:gauduchon-extension}
		Suppose that $\Theta_0$ extends to a positive current
		$\overline\Theta_0$ of bidegree $(n-1,n-1)$ on $X_0$ such
		that
		\[
		\partial\bar\partial\overline\Theta_0=0
		\]
		in the sense of currents on $X_0$. Then
		$\overline\Theta_0$ defines a weak Gauduchon structure
		on the singular space $X_0$.
		
		If, moreover, $\overline\Theta_0$ is smooth and strictly
		positive on the regular part and admits a smooth positive
		extension in the chosen category of singular Hermitian
		metrics, then it determines a Gauduchon metric in that
		category.
	\end{proposition}
	
	\begin{proof}
		By assumption, $\overline\Theta_0$ is a positive
		$(n-1,n-1)$-current and satisfies
		\[
		\partial\bar\partial\overline\Theta_0=0.
		\]
		This is precisely the current-theoretic Gauduchon condition
		for a positive $(n-1,n-1)$-form. The additional regularity
		and positivity assumptions give the corresponding metric
		interpretation whenever the chosen category of singular
		Hermitian metrics permits such an extension.
	\end{proof}
	
	\subsection{The degenerate Gauduchon construction}
	
	Combining the preceding results, we obtain the following
	conditional construction theorem.
	
	\begin{theorem}[Construction of degenerate Gauduchon metrics]
		\label{thm:degenerate-gauduchon}
		Let
		\[
		\pi:\mathcal X\longrightarrow\Delta
		\]
		be a proper holomorphic family whose noncentral fibers
		$X_t$ are smooth compact complex manifolds of dimension
		$n$. Suppose that:
		
		\begin{enumerate}
			\item The normalized solutions $u_t$ of the
			$(n-1)$-Hessian equation
			\[
			(\omega_t+dd^cu_t)^{n-1}\wedge\omega_t
			=f_t\omega_t^n
			\]
			satisfy uniform $L^\infty$ estimates.
			
			\item The forms
			\[
			\eta_t=\omega_t+dd^cu_t
			\]
			are strictly positive and uniformly equivalent to
			$\omega_t$.
			
			\item The normalized positive solutions $h_t$ of
			\[
			\partial\bar\partial
			(h_t\eta_t^{n-1})=0
			\]
			satisfy uniform positive upper and lower bounds and
			converge smoothly on compact subsets of
			$X_0^{\mathrm{reg}}$.
			
			\item The positive forms
			\[
			\Theta_t=h_t\eta_t^{n-1}
			\]
			admit a positive current extension
			$\overline\Theta_0$ to $X_0$ satisfying
			\[
			\partial\bar\partial\overline\Theta_0=0.
			\]
		\end{enumerate}
		
		Then the metrics
		\[
		\widetilde\omega_t
		=h_t^{1/(n-1)}(\omega_t+dd^cu_t)
		\tag{7.22}
		\]
		are Gauduchon metrics on $X_t$ and are uniformly equivalent
		to $\omega_t$. Moreover, they converge smoothly on compact
		subsets of $X_0^{\mathrm{reg}}$ to
		\[
		\widetilde\omega_0
		=h_0^{1/(n-1)}(\omega_0+dd^cu_0),
		\]
		and their $(n-1)$-st powers converge to
		$\overline\Theta_0$ in the sense of currents on $X_0$.
		
		In particular,
		\[
		\partial\bar\partial\overline\Theta_0=0.
		\]
		Thus the limiting positive $(n-1,n-1)$-current defines
		a weak degenerate Gauduchon structure on the singular
		central fiber.
	\end{theorem}
	
	\begin{proof}
		For every $t\neq0$, the strict positivity of $\eta_t$
		and the positivity of $h_t$ imply that
		$\widetilde\omega_t$ is a Hermitian metric. Furthermore,
		\[
		\widetilde\omega_t^{n-1}
		=h_t\eta_t^{n-1}.
		\]
		By the defining equation for $h_t$,
		\[
		\partial\bar\partial
		\widetilde\omega_t^{n-1}=0.
		\]
		Hence $\widetilde\omega_t$ is Gauduchon.
		
		The uniform equivalence follows from the uniform equivalence
		of $\eta_t$ and $\omega_t$, together with the uniform upper
		and lower bounds for $h_t$.
		
		The local smooth convergence follows from the convergence
		of $\eta_t$ and $h_t$ on compact subsets of
		$X_0^{\mathrm{reg}}$. Finally, the assumed current extension
		of $\Theta_t$ gives the limiting positive current
		$\overline\Theta_0$, and its
		$\partial\bar\partial$-closedness is part of assumption
		(4). This proves the theorem.
	\end{proof}
	
	\begin{remark}[Scope of the construction]
		The theorem gives a conditional construction of a
		degenerate Gauduchon structure. The principal unresolved
		analytic issues are the strict positivity and uniform
		equivalence of the Hessian-induced metrics, the uniform
		elliptic estimates for the conformal factors, and the
		extension of the limiting positive
		$(n-1,n-1)$-forms across the singular locus.
		
		In particular, the uniform $L^\infty$ estimates for $u_t$
		alone do not imply the required bounds for
		$\omega_t+dd^cu_t$ or for $h_t$. These estimates must be
		established independently.
		
		Finally, the construction concerns the Gauduchon condition
		\[
		\partial\bar\partial\widetilde\omega_t^{n-1}=0.
		\]
		It does not by itself solve a prescribed-Ricci Gauduchon
		equation. A further argument is required to relate the
		constructed metrics to any prescribed Ricci curvature
		condition.
	\end{remark}

	\section{Discussion and Open Problems}
	\label{sec:discussion}
	
	The purpose of this work is to develop a pluripotential-theoretic
	framework for studying Gauduchon geometry along degenerating
	families of compact complex manifolds. The central idea is to
	combine uniform estimates for complex $(n-1)$-Hessian equations
	with the conformal construction of Gauduchon metrics.
	
	The main geometric difficulty is that the existence of a
	Gauduchon metric on each smooth fiber does not automatically
	provide a family with uniform estimates as the degeneration
	parameter tends to zero. In particular, the behavior of the
	metrics near the singular locus of the limiting space may
	prevent compactness and may produce concentration of positive
	$(n-1,n-1)$-forms.
	
	Our approach separates the problem into two analytic stages.
	The first concerns the stability and compactness of solutions
	to complex Hessian equations. The second concerns the
	construction and convergence of the conformal factors that
	impose the Gauduchon condition. This separation clarifies
	which estimates arise from pluripotential theory and which
	require additional elliptic or geometric arguments.
	
	\subsection{The role of complex $(n-1)$-Hessian equations}
	
	The choice $m=n-1$ is motivated by the fact that the Gauduchon
	condition is expressed through a positive
	$(n-1,n-1)$-form:
	\[
	\partial\bar\partial\omega^{n-1}=0.
	\]
	The complex $(n-1)$-Hessian equation
	\[
	(\omega_t+dd^cu_t)^{n-1}\wedge\omega_t
	=f_t\omega_t^n
	\tag{8.1}
	\]
	provides a natural nonlinear model for studying such forms
	along a degenerating family.
	
	The pluripotential-theoretic framework suggests several
	useful estimates. Uniform volume-capacity inequalities can
	be used to derive uniform bounds for normalized solutions.
	Quantitative stability estimates can then yield convergence
	in capacity and, under suitable assumptions, convergence
	of the associated Hessian measures.
	
	These estimates are particularly important because the
	underlying Hermitian metrics need not be Kähler. Torsion
	terms may appear in integration-by-parts arguments and
	must be controlled uniformly. Consequently, the extension
	of Kähler pluripotential estimates to degenerating Hermitian
	families requires additional geometric hypotheses.
	
	We emphasize that equation (8.1) is a model equation rather
	than the Gauduchon condition itself. Even if
	\[
	\eta_t=\omega_t+dd^cu_t
	\]
	is positive definite, the form $\eta_t^{n-1}$ need not be
	$\partial\bar\partial$-closed. A conformal correction is
	therefore necessary.
	
	\subsection{The conformal construction and its limitations}
	
	For a positive Hermitian form $\eta_t$, the Gauduchon
	condition in its conformal class is equivalent to finding
	a positive function $h_t$ satisfying
	\[
	\partial\bar\partial
	(h_t\eta_t^{n-1})=0.
	\tag{8.2}
	\]
	The resulting metric
	\[
	\widetilde\omega_t
	=h_t^{1/(n-1)}\eta_t
	\tag{8.3}
	\]
	is Gauduchon.
	
	On each fixed smooth compact fiber, the classical
	Gauduchon theorem guarantees the existence of such a
	positive conformal factor. However, this existence result
	does not provide estimates uniform in $t$.
	
	In particular, uniform bounds for the Hessian potentials
	$u_t$ do not automatically imply uniform bounds for
	$\eta_t$, since the latter depend on the complex Hessians
	$dd^cu_t$. Likewise, uniform bounds for $\eta_t$ do not
	automatically imply uniform upper and lower bounds for
	$h_t$.
	
	Thus, a complete construction of degenerate Gauduchon
	metrics requires estimates for two distinct objects:
	\[
	\omega_t+dd^cu_t
	\qquad\text{and}\qquad
	h_t.
	\]
	The interaction between the complex Hessian equation and
	the conformal Gauduchon operator is an important part of
	the problem.
	
	\subsection{Convergence on the regular locus}
	
	The local convergence theory is more accessible than the
	global problem. If the background metrics converge smoothly
	on compact subsets of $X_0^{\mathrm{reg}}$, and if the
	Hessian potentials satisfy uniform local bounds and
	stability estimates, one can seek subsequential convergence
	to a bounded $m$-subharmonic potential on the regular locus.
	
	Under suitable continuity assumptions for mixed Hessian
	products, the limiting potential satisfies
	\[
	(\omega_0+dd^cu_0)^{n-1}\wedge\omega_0
	=f_0\omega_0^n
	\quad\text{on }X_0^{\mathrm{reg}}.
	\tag{8.4}
	\]
	
	Similarly, if the conformal factors converge smoothly
	locally, the corresponding Gauduchon metrics converge to
	a Hermitian metric $\widetilde\omega_0$ on
	$X_0^{\mathrm{reg}}$ satisfying
	\[
	\partial\bar\partial
	\widetilde\omega_0^{n-1}=0.
	\tag{8.5}
	\]
	
	The uniqueness of the normalized limiting solution is
	a natural condition for upgrading subsequential convergence
	to convergence of the entire family. Nevertheless, the
	normalization must be compatible with the degeneration:
	a normalization by the global supremum on $X_t$ may not
	pass directly to the regular locus if the maxima approach
	the singular set.
	
	\subsection{Concentration near the singular locus}
	
	One of the main obstacles to global convergence is the
	possible concentration of Hessian mass near
	$X_0^{\mathrm{sing}}$.
	
	Even when the potentials $u_t$ are uniformly bounded
	and converge locally away from the singular set, their
	Hessian measures may develop additional mass near
	$X_0^{\mathrm{sing}}$. Thus, local convergence on the
	regular locus does not by itself imply weak convergence
	on the entire central fiber.
	
	A natural condition to investigate is
	\[
	\lim_{\rho\to0}\sup_{t\neq0}
	\int_{\Phi_t^{-1}(U_\rho(X_0^{\mathrm{sing}}))}
	(\omega_t+dd^cu_t)^{n-1}\wedge\omega_t=0,
	\tag{8.6}
	\]
	where $U_\rho(X_0^{\mathrm{sing}})$ denotes a shrinking
	neighborhood of the singular locus and the corresponding
	sets in the nearby fibers are defined through suitable
	geometric identifications.
	
	Such a non-concentration estimate would allow one to
	pass from local convergence on the regular locus to global
	weak convergence of the Hessian measures.
	
	For the Gauduchon construction, the analogous problem
	concerns the positive forms
	\[
	\Theta_t=\widetilde\omega_t^{n-1}.
	\]
	One seeks uniform control of their mass near the singular
	set and a positive current extension
	\[
	\Theta_0\in
	\mathcal D'^{\,n-1,n-1}(X_0)
	\]
	satisfying
	\[
	\partial\bar\partial\Theta_0=0.
	\tag{8.7}
	\]
	
	This current-theoretic formulation is particularly natural
	for singular complex spaces, where a smooth positive
	definite Hermitian metric on the entire central fiber
	may not exist.
	
	\subsection{Open problem I: Uniform Hermitian
		$m$-Hessian estimates}
	
	The first major open problem is to establish uniform
	capacity and $L^\infty$ estimates for complex
	$m$-Hessian equations on degenerating Hermitian manifolds.
	
	More precisely, suppose that
	\[
	(\omega_t+dd^cu_t)^m\wedge\omega_t^{n-m}
	=f_t\omega_t^n,
	\qquad
	\sup_{X_t}u_t=0,
	\]
	and
	\[
	\sup_t\|f_t\|_{L^p(X_t,\omega_t^n)}<\infty,
	\qquad p>\frac nm.
	\]
	Under which geometric assumptions on the degeneration
	can one prove
	\[
	\sup_t\|u_t\|_{L^\infty(X_t)}<\infty?
	\tag{8.8}
	\]
	
	A satisfactory answer should identify geometric conditions
	that imply uniform volume-capacity inequalities and
	uniform comparison principles. In the Hermitian setting,
	the dependence of the constants on torsion and on the
	degenerating geometry must be understood.
	
	The special case $m=n-1$ is of particular interest because
	it is directly related to the Gauduchon construction.
	
	\subsection{Open problem II: Strict positivity of
		Hessian-induced forms}
	
	A second problem is to determine conditions ensuring that
	\[
	\eta_t=\omega_t+dd^cu_t
	\]
	is positive definite, rather than merely $(n-1)$-positive.
	
	The condition
	\[
	u_t\in SH_{n-1}(X_t,\omega_t)
	\]
	does not, in general, imply
	\[
	\omega_t+dd^cu_t>0.
	\]
	This distinction is essential because the conformal
	construction in (8.2) requires a genuine Hermitian metric.
	
	One possible direction is to seek second-order estimates
	for the Hessian potentials under stronger assumptions
	on the right-hand sides and the background geometry.
	Another is to replace the metric $\eta_t$ by a suitable
	positive Hermitian form constructed from the positive
	$(n-1,n-1)$-form associated with the Hessian equation.
	
	The latter approach may be more flexible because positive
	$(n-1,n-1)$-forms are the natural objects in Gauduchon
	geometry.
	
	\subsection{Open problem III: Uniform estimates for
		the conformal Gauduchon factors}
	
	The third problem concerns the family of elliptic equations
	\[
	\partial\bar\partial
	(h_t\eta_t^{n-1})=0,
	\qquad h_t>0.
	\tag{8.9}
	\]
	
	Although each smooth compact fiber admits a positive
	solution, it is not clear under which general assumptions
	one has uniform estimates of the form
	\[
	0<c\leq h_t\leq C<\infty
	\tag{8.10}
	\]
	with constants independent of $t$.
	
	One should also investigate uniform higher-order estimates
	for $h_t$ on compact subsets of the regular locus. Such
	estimates would provide a direct route to smooth local
	convergence of the Gauduchon metrics.
	
	The main difficulty is that the elliptic operators
	associated with (8.9) vary with the background metrics
	and may lose uniform ellipticity or uniform geometric
	control near the singular set.
	
	\subsection{Open problem IV: Extension of positive
		$(n-1,n-1)$-forms}
	
	A central geometric problem is the extension of the
	limiting form
	\[
	\Theta_0=\widetilde\omega_0^{n-1}
	\]
	from $X_0^{\mathrm{reg}}$ to the entire singular space.
	
	More precisely, one asks whether the local positive form
	$\Theta_0$ admits an extension to a positive current
	$\overline\Theta_0$ on $X_0$ such that
	\[
	\partial\bar\partial\overline\Theta_0=0.
	\tag{8.11}
	\]
	
	This problem involves both positivity and the behavior
	of the current near the singular locus. Uniform local
	mass bounds, non-concentration estimates, and suitable
	extension theorems for positive currents are expected
	to play an important role.
	
	A positive answer would provide a natural weak
	Gauduchon structure on the singular central fiber.
	
	\subsection{Open problem V: Uniqueness and global
		stability}
	
	Another question is whether the limiting
	$(n-1)$-Hessian equation
	\[
	(\omega_0+dd^cu)^{n-1}\wedge\omega_0
	=f_0\omega_0^n
	\]
	admits a unique normalized bounded solution on
	$X_0^{\mathrm{reg}}$.
	
	The answer may depend on the pluripotential-theoretic
	class in which solutions are considered and on the
	behavior of the solutions near the singular set.
	
	A useful objective is to establish a stability estimate
	of the form
	\[
	\operatorname{Cap}_{n-1,t}
	\bigl(\{|u_t-v_t|>\varepsilon\}\bigr)
	\leq
	C\varepsilon^{-\alpha}
	\|f_t-g_t\|_{L^1(X_t)}^\beta,
	\tag{8.12}
	\]
	with constants independent of $t$.
	
	The principal challenge is to derive such an estimate
	from uniform comparison and mixed Hessian inequalities,
	including all torsion contributions. Once established,
	it could provide a quantitative foundation for the
	convergence of solutions and their Hessian measures.
	
	\subsection{Open problem VI: Relation with prescribed-Ricci
		Gauduchon equations}
	
	Finally, it is natural to ask whether the pluripotential
	construction developed here can be incorporated into
	prescribed-Ricci problems in Hermitian geometry.
	
	The Gauduchon condition
	\[
	\partial\bar\partial\widetilde\omega^{n-1}=0
	\]
	is distinct from a prescribed-Ricci equation. Therefore,
	the construction of a Gauduchon metric through the
	$(n-1)$-Hessian equation does not by itself solve a
	prescribed-Ricci problem.
	
	A further objective is to understand whether the
	uniform estimates obtained from complex Hessian equations
	can be combined with the elliptic equations governing
	the Chern-Ricci curvature. Such a theory would require
	a compatible treatment of the conformal factor, the
	volume form, and the torsion of the evolving Hermitian
	metrics.
	
	This direction may provide a broader connection between
	pluripotential theory, Gauduchon geometry, and the
	analysis of complex geometric equations on singular
	spaces.
	
	\subsection{Concluding remarks}
	
	The degenerate Gauduchon problem brings together several
	aspects of complex geometry: the nonlinear analysis of
	complex Hessian equations, the conformal theory of
	Gauduchon metrics, and the compactness theory of positive
	currents on singular spaces.
	
	The main conceptual advantage of the present framework
	is that it separates the construction of positive
	$(n-1,n-1)$-forms from the problem of obtaining a smooth
	Hermitian metric on the singular limit. This distinction
	allows one to formulate meaningful limiting statements
	even when the central fiber is singular.
	
	The most important remaining tasks are to establish
	uniform Hermitian Hessian estimates, control the conformal
	Gauduchon factors, and prevent concentration near the
	singular locus. Resolving these problems would provide
	substantial progress toward the Degenerate Gauduchon
	Conjecture and clarify the role of pluripotential theory
	in the study of degenerating complex manifolds.


	\section*{Declarations}
	The author declares that there are no competing interests.

\end{document}